\documentclass[12pt,reqno]{amsart}
\usepackage{amsmath,amssymb,amsthm}
\usepackage[a4paper,textwidth=13.5cm,textheight=26.6cm]{geometry}
\usepackage{url}
\usepackage{tikz}

\newtheorem{theorem}{Theorem}
\newtheorem{lemma}[theorem]{Lemma}
\newtheorem{proposition}[theorem]{Proposition}
\newtheorem{corollary}[theorem]{Corollary}

\title[Minimal subcovers and weak choice]{Weak choice and diameter thresholds for minimal subcovers in real trees}
\author{Xing-Yu Hu}
\address{School of Mathematics and Statistics,\newline
Hanjiang Normal University, Shiyan, Hubei, China}
\date{}

\begin{document}
\lefthyphenmin=2\relax
\righthyphenmin=3\relax
\begin{abstract}
We prove in ZF that a family of balls of radii at least $r>0$, each open
or closed, in a real tree of diameter at most $2r$ has an
inclusion-minimal subfamily with the same union if the number of balls
containing each point has a common finite bound or if each point belongs
to finitely many balls and the tree is complete.
Over all such trees, the point-finite assertion without completeness
is equivalent to countable choice for nonempty finite sets.

For $D>2r$ and an integer $m\geq2$, consider locally finite covers of real
trees of diameter at most $D$ by balls of radii at least $r$, with cover
order at most $m$, meaning that each point belongs to at most that many
balls. We prove that the existence of a minimal subcover for every such
cover is equivalent to $\mathrm{AC}_{\leq m-1}$ for all-open or
all-closed covers and to $\mathrm{AC}_{\leq m}$ when both types are allowed.
Here $\mathrm{AC}_{\leq k}$ denotes choice for families of nonempty sets
of size at most $k$.
If local finiteness is not assumed, then for the same diameter and
radius bounds and $m\in\{2,3,4\}$ the exact principle is
$\mathrm{AC}_{\leq m-1}$ for all-open covers.
It is $\mathrm{AC}_{\leq m}$ for all-closed covers and also for the
class allowing both ball types.

For families of nonempty convex sets in real trees, we show that the
existence of an inclusion-minimal subfamily with the same union whenever
at most four sets contain each point is equivalent over ZF to choice for
pairs and triples. We prove sufficiency by four-coloring chordal graphs
with no clique on five vertices.
At order at most three for open convex sets, the exact principle is
choice for pairs when the union is connected and choice for pairs and
triples for arbitrary unions.
\end{abstract}
\maketitle

\section{Introduction}

We ask how much choice is needed for minimal subcovers and minimal
subfamilies in real trees. For balls, we compare the diameter of the tree
with twice the lower bound on the radii. For open convex families, we
distinguish connected unions from arbitrary unions.

A subfamily $\mathcal V$ of a family $\mathcal U$ is
\emph{inclusion-minimal with the same union} if
\[
 \bigcup\mathcal V=\bigcup\mathcal U
 \quad\text{and}\quad
 \bigcup(\mathcal V\setminus\{U\})
 \ne\bigcup\mathcal U\qquad(U\in\mathcal V).
\]
Such a subfamily is a minimal subcover when $\mathcal U$ covers its space \cite[Section~1, p.~1 of the arXiv version]{BanakhVanDerZypen2019}.
In the covering assertions, families are sets of distinct
nonempty subsets, not indexed lists with repeated members.
A point of $U\in\mathcal U$ is private to $U$ if it belongs
to no other member of $\mathcal U$. A subfamily with the same union is least if it is
contained in every subfamily with that union. A family has
\emph{cover order} at most $m$ if each point belongs to at most $m$
members. It is point-finite if each point belongs to finitely many
members \cite[p.~673]{Junnila1979}, and locally finite in a space if each point of that space
has a neighborhood meeting only finitely many members
\cite[Definition~3(i), p.~69]{KeremedisTachtsisWajch2021}.
Throughout, we work in ZF\@. A metric space is called \emph{complete}
if every Cauchy sequence converges. A Cauchy filter is a proper filter
with a member of diameter less than $\varepsilon$ for each $\varepsilon>0$.
Convergence of all Cauchy filters implies completeness because the
tails of a Cauchy sequence generate a Cauchy filter.
The existence of a witness at each index does not in general imply
that a choice function exists on the whole index set.

For $n\geq1$, let $\mathrm{AC}_n$ say that every family of
$n$-element sets has a choice function \cite[Section~7.4, p.~107]{Jech1973}. We write
$\mathrm{AC}_{\leq m}$ for the analogous assertion for nonempty
sets of size at most $m$, and $\mathrm{AC}_{\mathrm{fin}}$ for the assertion that
every family of nonempty finite sets has a choice function
\cite[Definition~8(1), p.~71]{KeremedisTachtsisWajch2021}.
In ZF, for each fixed $m$,
$\mathrm{AC}_{\leq m}$ is equivalent to the conjunction
of $\mathrm{AC}_n$ for $1\leq n\leq m$. In particular,
$\mathrm{AC}_2$ implies $\mathrm{AC}_4$ by a result of Tarski
\cite[Example~7.12, pp.~107--108, and p.~118]{Jech1973}.
Thus $\mathrm{AC}_2\wedge\mathrm{AC}_3$ is equivalent to
$\mathrm{AC}_{\leq4}$.
We write $\mathrm{CAC}_{\mathrm{fin}}$ for the axiom of
countable choice for nonempty finite sets, with the countable
family indexed by the positive integers
\cite[Definition~8(12), p.~71]{KeremedisTachtsisWajch2021}. For a set $A$ and a positive integer $j$,
write $[A]^j=\{e\subseteq A:|e|=j\}$.

Arens and Dugundji use Zorn's lemma to obtain a minimal subcover
of a point-finite open cover
\cite[proof of Theorem~2.4, p.~142]{ArensDugundji1950}, as recalled by
Howard and Tachtsis \cite[Section~1, following Remark~1]{HowardTachtsis2014}.
Levshenko gives a transfinite deletion proof for point-finite open covers
\cite[strengthening of Lemma~1, p.~480]{Levshenko1957}.
Kelley states the set version and attributes it to Arens and Dugundji
\cite[Chapter~5, Problem~V(b), p.~171]{Kelley1975}.
Minimal cover properties without the axiom of choice have been
studied in \cite{HowardTachtsis2014,Tachtsis2017,Tachtsis2018,Tachtsis2025}.
Banakh and van der Zypen attribute to Klim\'o the result that every
point-finite family of sets has an inclusion-minimal subfamily with
the same union \cite[Proposition~3.4(1), p.~3046]{BanakhVanDerZypen2019}.
Their arXiv version gives a proof using Zorn's lemma
\cite[proof of Proposition~3.4(1), pp.~4--5 of arXiv version~2]{BanakhVanDerZypen2019}.
Tachtsis asks whether the Boolean Prime Ideal Theorem implies
that every point-finite open cover has a minimal subcover, and
whether the latter assertion implies $\mathrm{AC}_{\mathrm{fin}}$,
$\mathrm{CAC}_{\mathrm{fin}}$ or countable choice for pairs
\cite[Section~4, Open questions~1 and~2]{Tachtsis2025}.
Proposition~\ref{prop:pointfinite-ac} shows that the
universal assertion is equivalent to the full axiom of choice,
even for exactly twofold open covers of discrete metric spaces.
To derive choice from the covering assertion, we translate
the classical complete-graph maximal-independent-set construction
into a covering argument
\cite[Theorem~7, pp.~94--95]{Spanring2014}. For the equivalent maximal-clique
formulation, see \cite[Theorems~2.4 and~6.3.2, pp.~13 and~123]{Friedman2011}.
For the corresponding choice principles for disjoint unions of
complete graphs of a fixed finite size, see
\cite[p.~126]{Mycielski1961} and
\cite[Proposition~3.2, p.~145]{Banerjee2023}.
A real tree is a geodesic metric space in which any two distinct
points are joined by a unique arc
\cite[abstract and Definition~1.2, p.~2 of arXiv version~2]{AksoyBormanWestfahl2008}. We allow the empty tree, with diameter zero, and write
$[x,y]$ for the geodesic segment, with $[x,x]=\{x\}$.
In a metric space $T$ with metric $d$, write
$B_T(c,R)=\{x\in T:d(c,x)<R\}$ and
$\overline B_T(c,R)=\{x\in T:d(c,x)\leq R\}$ for the open and closed
balls, respectively, where $c\in T$ and $R>0$. The subscript may instead
specify the metric, as in $B_d$, or be omitted when the space is clear.
A subset is geodesically convex if it contains the segment between
any two of its points \cite[Section~2.4, p.~1435]{Guirardel2004}. Open balls in a real tree are convex
\cite[Corollary~1.14, p.~5 of arXiv version~2]{AksoyBormanWestfahl2008}.
Closed balls are convex as intersections of open balls with the same
center and larger radii. Arbitrary open subsets need not be connected. An assertion for arbitrary
unions implies its restriction to covers of the entire tree.
A nonempty connected subset of a real tree is convex
\cite[Section~1.1, p.~851]{Guirardel2005} and is itself a
real tree with the restricted metric, although it need not be complete.

We determine the exact choice principle for point-finite ball families
at the diameter bound $2r$ when all radii are at least $r$ in
Theorem~\ref{thm:diam2-exact-cacfin}. For convex families of cover order
at most four in real trees, we obtain the exact principle in
Theorem~\ref{thm:fourfold-main}.

For open convex families of order at most three, we show that requiring
the union to be connected changes the choice principle. We use the
chordality of intersection graphs of convex families in real trees,
including infinite graphs. All
graphs are simple and undirected. A graph is chordal if it has no induced cycle of length
at least four \cite[p.~47]{Gavril1974}, and $K_n$ denotes the complete graph on $n$ vertices.
A proper $k$-coloring assigns one of $k$ fixed colors to each vertex
so that adjacent vertices receive different colors. For the classical
subtree-intersection characterization of finite chordal graphs, see
Gavril \cite[Theorem~3, p.~51]{Gavril1974} and
Buneman \cite[Theorems~2.1 and~2.7]{Buneman1974}.
Gy\'arf\'as and Lehel report the earlier characterization by L.~Sur\'anyi
\cite[p.~584]{GyarfasLehel1970}.
Under the axiom of choice, the compactness theorem of de Bruijn and
Erd\H{o}s states that for a fixed positive integer $k$, a graph is
$k$-colorable whenever every finite subgraph is $k$-colorable
\cite[Theorem~1, pp.~371--372]{DeBruijnErdos1951}.
Over ZF, the case $k=2$ is equivalent to choice for pairs
\cite[Section~1, pp.~125--126]{Mycielski1961}
(see \cite[Proposition~3.6, p.~147]{Banerjee2023} for a later account).
For each fixed $k\geq3$, the compactness principle for arbitrary graphs
is equivalent to the Boolean Prime Ideal Theorem
\cite[Section~2(12), p.~366]{BanerjeeGyenis2021}.
L\"auchli obtains the implication from three-coloring compactness to
this theorem by associating to each nontrivial Boolean algebra a graph
whose finite subgraphs are all three-colorable and for which
three-colorability implies the existence of a prime ideal in the algebra
\cite[abstract]{Lauchli1971}.
Halbeisen proves directly that three-coloring compactness implies
$k$-coloring compactness for every integer $k\geq2$, without invoking
the Boolean Prime Ideal Theorem
\cite[Section~2, pp.~166--169]{Halbeisen2017}. He notes on pp.~165--166
that the proof uses essentially the same ideas as the argument for
L\"auchli's theorem published by Cowen and attributed there to Mycielski
\cite[Theorem~4, pp.~236--237]{Cowen1990}.

We seek three- and four-colorings of chordal graphs under finite-choice
axioms. Under full choice, the bounded-clique-number case follows from
Halin's theorem that chordal graphs without infinite cliques are
perfect \cite{Halin1980}.
His later exposition attributes this conjecture to Wagon
\cite[Theorem~4, p.~193]{Halin1984Chapter}.
In ZFC, Gavril \cite[abstract]{Gavril1972} characterized infinite chordal graphs
by the existence of an $R$-orientation, an acyclic orientation in
which the in-neighbors of each vertex form a clique.
Galvin and Komj\'ath proved that the assertion that every
graph has a chromatic number is equivalent to full choice
\cite[Theorem~1, p.~72]{GalvinKomjath1991}.
With the axiom of choice, Halin proved that chordal graphs without infinite cliques admit
tree-decompositions into maximal cliques \cite{Halin1984Tree}
\cite[Section~2, pp.~191--192, and Theorem~2$'$, p.~192]{Halin1984Chapter}.
For a modern statement and proof, see
\cite[Theorem~1.1, p.~1, and proof of Theorem~1.2, pp.~4--5]{PitzRealSchaut2026}.
Two further sufficient conditions are known in ZFC. K\v r\'i\v z and Thomas
obtain such decompositions for chordal graphs when a common finite bound
exists on the sizes of the intersections of distinct maximal cliques
\cite[Proposition~3.4, p.~181]{KrizThomas1990}. Pitz, Real and Schaut obtain
them for chordal graphs without a strict comb of cliques
\cite[Theorem~1.2 and the preceding definition, p.~2]{PitzRealSchaut2026}.
In their terminology, such a comb consists of a countably infinite clique
$\{v_1,v_2,\ldots\}$ and, for each $i>1$, a vertex whose neighbors
in the clique are exactly $v_1,\ldots,v_{i-1}$.
For connected graphs in this class, their construction starts at a
prescribed maximal clique and extends into each remaining component
using its clique neighborhood
\cite[Lemma~2.1, pp.~3--4, Corollary~2.2, p.~4, and proof of Theorem~1.2, pp.~4--5]{PitzRealSchaut2026}.
Clique separators also underlie successive decompositions of chordal
graphs. For the finite decomposition into blocks
and separators, see \cite[Sections~2.1 and~2.3]{CastellviDrmotaNoyRequile2024}.
Jacobs and Knappe describe the successive decompositions
\cite[Section~1.3]{JacobsKnappe2026} using the trees of tree-decompositions
of Carmesin, Hamann and Miraftab \cite[Section~6]{CarmesinHamannMiraftab2022}.
Chudnovsky, Nguyen, Scott and Seymour show that a family with a chordal
intersection graph and the finite Helly property (every nonempty finite
pairwise intersecting subfamily has nonempty intersection) consists of
vertex sets of subtrees of a tree on the ground set if each point belongs
to finitely many infinite members
\cite[Section~1 and Theorem~1.1, pp.~1--2]{ChudnovskyNguyenScottSeymour2026}.
Their proof uses Zorn's lemma
\cite[assertion~(1) in the proof of Theorem~2.1, p.~3]{ChudnovskyNguyenScottSeymour2026}. For our results on convex families of
orders three and four, we construct the required colorings using choice
for pairs and, when needed, triples.
Komj\'ath also studied the chromatic numbers of
uncountable chordal graphs \cite{Komjath2015}.
We use the finite-choice separation given by Jech
\cite[Example~7.13, pp.~108--109]{Jech1973}.
Our coloring arguments use edge differences in finite abelian groups.
For chordal graphs without $K_4$, we orient the edges so that each
triangle is cyclically oriented. This is the cyclic orientation
condition for chordal graphs, related to the finite-graph results in
\cite[Section~5]{BarotGeissZelevinsky2006} and
\cite[Theorem~1]{Speyer2005}. Gurvich shows that a finite graph is
cyclically orientable precisely when the incidence graph of its edges
and chordless cycles is a forest
\cite[Theorem~2(i), p.~3 of the 2005 technical report]{Gurvich2008}. Two-coloring compactness
under $\mathrm{AC}_2$ \cite[Proposition~3.6, Case~2, p.~147]{Banerjee2023}
also gives the orientation step by expressing
equality and reversal of ordered edges as two-color constraints.
For chordal graphs without $K_5$, we form a quotient of the
anti-Gallai graph, whose vertices are the edges of the original
graph, two being adjacent if they lie in a common triangle
\cite[Section~1, pp.~179--180]{Le1996}. Le derives anti-Gallai
three-colorings from vertex four-colorings and reformulates the
Four Color Theorem in anti-Gallai terms
\cite[Propositions~2.3 and~2.4, pp.~181--182]{Le1996}.
The quotient equates opposite edges of each $K_4$,
as required in a three-coloring of the edges with distinct colors
on each triangle \cite[Lemma~3, p.~210]{Szabo2012}. For the relation
between such edge colorings and three-colorings of anti-Gallai graphs,
see \cite[Remark~1]{LakshmananBujtasTuza2012}.
Gavril's finite clique-tree representation
\cite[clique-tree construction in the proof of Theorem~3, p.~52]{Gavril1974}
also gives the quotient structure. Take the quotient in each maximal
clique and identify the classes of shared edges along the clique tree.
We use finite witnesses to show that the quotient has no simple cycle of
length at least four, even when the original graph is infinite.
To obtain a four-coloring of the original graph under
$\mathrm{AC}_2\wedge\mathrm{AC}_3$, we first three-color the quotient and
then sum edge differences along finite walks.

\begin{theorem}\label{thm:triple-main}
The following equivalences hold over ZF\@.
\begin{enumerate}
\item\label{itm:connected-three}
Choice for pairs is equivalent to the following.
Every family of nonempty open convex subsets of a real tree has an
inclusion-minimal subfamily with the same union whenever the family
has connected union and cover order at most three.
\item\label{itm:arbitrary-three}
Choice for pairs and triples is equivalent to the following.
Every family of nonempty open convex subsets of a real tree has an
inclusion-minimal subfamily with the same union whenever the family
has cover order at most three.
\end{enumerate}
Neither assertion requires local finiteness. The choice
principles remain necessary even when the families are
locally finite and their ambient real trees are bounded and complete.
\end{theorem}

For open convex families of cover order at most four, the choice
strength is the same for connected and arbitrary unions. The coloring
argument also covers convex sets that are not necessarily open.

\begin{theorem}\label{thm:fourfold-main}
The following assertions are equivalent over ZF\@.
\begin{enumerate}
\item $\mathrm{AC}_2\wedge\mathrm{AC}_3$ holds.
\item Every family of nonempty geodesically convex subsets of a
real tree has an inclusion-minimal subfamily with the same union
whenever the family has cover order at most four.
\item Every family of nonempty open convex subsets of a real
tree has an inclusion-minimal subfamily with the same union
whenever the family has connected union and cover order at most four.
\item Every cover of a complete real tree by nonempty open metric
balls has a minimal subcover whenever its order is at most four.
\end{enumerate}
For the implication from the ball-cover assertion to
$\mathrm{AC}_2\wedge\mathrm{AC}_3$, it suffices to consider locally
finite equal-radius ball covers on bounded complete trees.
\end{theorem}

For locally finite covers of the entire tree, we determine the choice
strength at every fixed finite order. The sufficient direction applies to
locally finite open convex covers, not only ball covers. For necessity we
construct equal-radius ball covers on trees whose diameters exceed twice
the common ball radius by arbitrarily little.

\begin{theorem}\label{thm:ball-main}
Fix $r>0$, $\varepsilon>0$, and an integer $m\geq2$.
Over ZF, the following statements are equivalent.
\begin{enumerate}
\item $\mathrm{AC}_{\leq m-1}$ holds.
\item Every locally finite cover of order at most $m$
by nonempty open convex subsets of any real tree has a
minimal subcover.
\item Every locally finite cover of order at most $m$
by open metric balls of radius $r$ on any complete real tree
of diameter at most $(2+\varepsilon)r$ has a minimal subcover.
\end{enumerate}
\end{theorem}

Under $\mathrm{AC}_{\mathrm{fin}}$, every locally finite convex family has
a minimal subfamily with the same union, without an order bound.

\begin{theorem}\label{thm:ball-unbounded}
Fix $r>0$ and $\varepsilon>0$.  Over ZF, the following
statements are equivalent.
\begin{enumerate}
\item $\mathrm{AC}_{\mathrm{fin}}$ holds.
\item\label{itm:ball-unbounded-local} Every locally finite family of nonempty geodesically convex subsets
of any real tree has an inclusion-minimal subfamily with the same union.
\item Every locally finite cover by open metric balls of radius
$r$ on any complete real tree of diameter at most
$(2+\varepsilon)r$ has a minimal subcover.
\end{enumerate}
\end{theorem}

At the exact threshold $2r$, we obtain a different choice principle for
point-finite ball families when the tree may be incomplete.
The ball family need not cover the entire tree.

\begin{theorem}\label{thm:diam2-exact-cacfin}
Fix $r>0$. The following assertions are equivalent over ZF\@.
\begin{enumerate}
\item\label{itm:diam2-cacfin} $\mathrm{CAC}_{\mathrm{fin}}$ holds.
\item\label{itm:diam2-pointfinite} Every point-finite family of
distinct open or closed balls of radii at least $r$ on every metric
$\mathbb R$-tree of diameter at most $2r$ has an inclusion-minimal
subfamily with the same union.
\item\label{itm:diam2-local} For every locally compact, incomplete metric $\mathbb R$-tree $T$
of diameter exactly $2r$ satisfying
\[
 \sup_{y\in T}d(x,y)<2r\qquad(x\in T),
\]
every locally finite cover of $T$ by open balls of radius $r$
has a minimal subcover. These covers have the finite-intersection
property, meaning that every nonempty finite subfamily has nonempty
intersection.
\end{enumerate}
The equivalence also holds with closed balls in assertion~\ref{itm:diam2-local}.
\end{theorem}

Theorem~\ref{thm:local-convex-mixed} treats locally finite convex
families of finite order with arbitrary unions and with members
that need not be open.

Delhomm\'e and Morillon characterized $\mathrm{CAC}_{\mathrm{fin}}$
through spanning trees of locally finite connected graphs
\cite[Theorem~2, p.~175]{DelhommeMorillon2006}. Stawiski characterized
the same principle by the existence of chromatic numbers for infinite
locally finite connected graphs with well-orderable color sets
\cite[arXiv version~3, Theorem~5 (KL4), p.~6]{Stawiski2023}.
For the same class of graphs, Banerjee and Moln\'ar established the
chromatic-number equivalence without requiring well-orderable color
sets and obtained a characterization through minimal edge covers
\cite[arXiv version~3, Theorems~4.2(4) and~5.1(4), pp.~6 and~9, and footnote~2, p.~2]{BanerjeeMolnarGopaulsingh2024}.
Banerjee obtained another characterization through maximal independent
sets in locally finite connected graphs
\cite[Proposition~3.3, pp.~145--146]{Banerjee2023}.
Theorem~\ref{thm:diam2-exact-cacfin}
also treats point-finite ball families without local finiteness.
To establish the necessity of $\mathrm{CAC}_{\mathrm{fin}}$, we construct
incomplete, locally compact and $\sigma$-compact trees with diameter
exactly $2r$ and equal-radius covers satisfying the finite-intersection
property.

If a real tree has diameter less than $2r$, every point-finite family of
open or closed balls of radii at least $r$ in that tree is finite in ZF\@. Corollary~\ref{cor:diameter-order-phase}
determines the choice strength by diameter, cover order, and whether
open and closed balls may occur in the same cover. Equal-radius balls
witness every reverse implication requiring choice.
Without assuming local finiteness, we give the classification by tree
diameter and ball type for covers of an entire real tree by balls of
radii at least $r$ and with order bounds two through four.
Suppose a real tree of diameter $2r$ contains a point $q$ within distance
$r$ of every point. In a point-finite family of balls of radii at least
$r$, the balls containing $q$ form a finite core. The midpoint of a diametral pair gives such
a point whenever the diameter is attained. In general a center is
available in an extension obtained by adjoining at most one point.

A hypergraph $(V,\mathcal E)$ consists of a set $V$ of vertices and a family
$\mathcal E$ of nonempty subsets of $V$, called edges. A vertex cover is a subset
$D\subseteq V$ meeting every $e\in\mathcal E$
\cite[Section~1, p.~1]{CsernakSoukup2023}.
For each integer $k\geq2$, Theorem~\ref{thm:threefold-representation-criterion}
characterizes which hypergraph vertex-cover relations can be realized by
locally finite covers of order at most $k$ by contractible open metric
balls on contractible complete geodesic spaces. The condition is that
each hyperedge contain a member of the same edge family of size at
most $k-1$. A subfamily covers the space exactly when it contains a
fixed ball and its other balls are indexed by a vertex cover. In spaces with
well-orderable networks, point-finite families
of open or regular closed sets have minimal subfamilies with the
same union in ZF. On a separable real tree, the conclusion also holds
for point-finite families whose members are each either open or both
closed and convex.

\section{Colorings and minimal subfamilies}

As Csern\'ak and Soukup report \cite[Section~2, p.~3]{CsernakSoukup2023},
Komj\'ath \cite{Komjath2019} observed that Klim\'o's Theorem~5
\cite{Klimo1993} gives a minimal vertex cover whenever the vertices of
a hypergraph admit a well-order in which each edge has a greatest vertex.
Ahlswede and Khachatrian state the dual result of Klim\'o for covers
admitting a well-order in which the members containing each point
have a greatest member \cite[the theorem following Theorem~4$'$, p.~39]{AhlswedeKhachatrian2000}.
Erd\H{o}s and Soukup give Klim\'o's characterization of families
with such a well-ordering in terms of edge representatives
\cite[Theorem~2.4, p.~150]{ErdosSoukup2007}.
Levshenko's proof deletes redundant members one at a time along a
well-order \cite[strengthening of Lemma~1, p.~480]{Levshenko1957}.
Tachtsis uses transfinite recursion for well-ordered point-finite
open covers \cite[Theorem~4.1]{Tachtsis2025}. The incidence hypergraph has the cover members as vertices and the sets
of members containing each point of the union as edges. Covering the union
is equivalent to meeting every edge
\cite[finite case, Definition~2.7 and the following equivalence, p.~5 of arXiv v3]{CruzGiustiItskovKronholm2019}.
The condition below is the ordinal analogue of a unique-maximum coloring
\cite[Definition~1.1]{CheilarisKeszeghPalvolgyi2013}.
Even and Smorodinsky use the unique maximum to hit an uncovered edge
\cite[Section~4.1, p.~75]{EvenSmorodinsky2014}. We proceed in increasing
order of the largest colors rather than ordering the individual cover
members, treating all points with the same largest color together.

\begin{lemma}\label{lem:color-deletion}
Let $\mathcal F$ be a family of distinct nonempty subsets of a set
$X$, let $A\subseteq\bigcup\mathcal F$, and let
$c:\mathcal F\to\lambda$ be a coloring by an ordinal. Suppose that for
each $x\in A$ there is a unique member containing $x$ whose color is
largest among the colors of all members containing $x$. Then, in ZF,
there is a subfamily of $\mathcal F$ that covers $A$ and is
inclusion-minimal among the subfamilies covering $A$.
In particular, if $\mathcal F$ is point-finite and members of the same
color are pairwise disjoint, then $\mathcal F$ has an inclusion-minimal
subfamily with the same union.
\end{lemma}

\begin{proof}
For $x\in A$, let $m(x)$ be the largest color of a member containing
$x$. By transfinite recursion, at stage $\alpha<\lambda$ retain all
members $U$ of color $\alpha$ for which there is an $x\in A\cap U$
with $m(x)=\alpha$ that is not covered by any previously retained
member. Every point $x\in A$ is covered by the end of stage $m(x)$,
since otherwise its unique member of color $m(x)$ is retained at that
stage. A point of $A$ witnessing the retention of $U$ belongs to no earlier
retained member, no other member of the same color and no member of
larger color. It is therefore private to $U$ in the retained family,
and deleting $U$ leaves a point of $A$ uncovered. This proves minimality
without a simultaneous choice of private points.
If the family is point-finite and members of each color are pairwise
disjoint, then each point in the union belongs to a unique member of
largest color. Taking $A=\bigcup\mathcal F$ proves the last assertion.
\end{proof}

\begin{lemma}\label{lem:intersection-chordal}
Let $\mathcal U$ be a family of nonempty geodesically convex
subsets of a real tree $T$. Every nonempty finite pairwise
intersecting subfamily has nonempty intersection. The intersection
graph $G$ of $\mathcal U$, with its distinct members as vertices,
is chordal. For every positive integer $m$, the cover order of
$\mathcal U$ is at most $m$ if and only if $G$ contains no $K_{m+1}$. If $\mathcal U$
is nonempty, its members are open, and $\bigcup\mathcal U$
is connected, then $G$ is connected.
\end{lemma}

\begin{proof}
For three pairwise intersecting convex sets, take a point from each
pairwise intersection. The median of these points is the common point
of the three segments joining them in pairs
\cite[Theorem~1.12, p.~5 of arXiv version~2]{AksoyBormanWestfahl2008}. It belongs to all three
sets \cite[Lemma~1, p.~50]{Gavril1974}.
For the induction step, intersect two of the sets and use the
three-set property to see that their intersection meets every
remaining set. The cases of one and two sets hold by hypothesis,
so this proves the finite Helly property. Consequently, $G$ contains a clique of size $m+1$ if and only if some $m+1$
members of $\mathcal U$ have a common point.

For finite subtree intersection graphs, chordality follows from
Gavril's characterization \cite[Theorem~3, p.~51]{Gavril1974}.
To prove chordality here, suppose $U_0,\ldots,U_{k-1}$ form an induced cycle
of length $k\geq4$, with indices taken modulo $k$. For each $i<k$,
choose $x_i\in U_i\cap U_{i+1}$. Fix a root $o$ and let $p_i$
be the median of $o,x_{i-1},x_i$.
Choose $j$ for which $d(o,p_j)$ is largest. On $[o,x_{j-1}]$,
the point $p_j$ lies between $p_{j-1}$ and $x_{j-1}$, so it belongs
to $U_{j-1}$. On $[o,x_j]$ it likewise lies between $p_{j+1}$
and $x_j$, so it belongs to $U_{j+1}$. These members would give
a chord of the cycle.

For the last assertion, assume that $\mathcal U$ is nonempty,
its members are open, and its union is connected. If $G$ is
disconnected, the unions over one graph component and its complement separate
$\bigcup\mathcal U$ into two disjoint nonempty
relatively open sets, contradicting connectedness.
\end{proof}

To pass from edge differences to vertex colors, we use a path-sum
observation for chordal graphs. Let $G$ be a
chordal graph and let $A$ be a finite abelian group, written additively.
Suppose that a function $d$ on the ordered adjacent pairs of $G$
with values in $A$ satisfies
\[
 d(v,u)=-d(u,v),\qquad
 d(u,v)+d(v,w)+d(w,u)=0.
\]
The first identity holds for every ordered adjacent pair $(u,v)$, and
the second for every ordering $(u,v,w)$ of the vertices of a triangle.
Then the sum of $d$ along every finite closed walk is zero.
The walk of length zero and every two-edge return have sum zero. The sum
around a triangle vanishes by the second identity. A closed walk of length
at least four that is not a simple cycle splits at a repeated vertex into
shorter closed walks.
For a simple cycle of length at least four, a chord splits the cycle
into two shorter cycles, with the contributions from the chord
canceling. Induction on length proves the assertion.

For each nonempty connected component $C$ of $G$, let
$\mathcal S_C(d)$ be the set of functions $f:V(C)\to A$ satisfying
\[
 f(v)-f(u)=d(u,v)
\]
for every ordered adjacent pair $(u,v)$ in $C$.
Fix one component $C$ and a vertex $o\in V(C)$. For any prescribed
$f(o)\in A$, define $f(v)$ by adding to $f(o)$ the sum of $d$
along any finite walk from $o$ to $v$. The closed-walk identity
makes the value independent of the walk, with no simultaneous choice
of walks. Appending an edge gives the required difference, and
summing along a walk proves uniqueness. Thus evaluation at $o$
is a bijection from
$\mathcal S_C(d)$ onto $A$. In particular, these solution sets
are defined and have size $|A|$ without simultaneously choosing
vertices from the components. This is the additive form of the
usual balance and switching argument for gain graphs
\cite[Lemma~5.3, pp.~44--45]{Zaslavsky1989}, using finite walks rather than
spanning trees.

\begin{lemma}\label{lem:connected-chordal}
Assume $\mathrm{AC}_2$.  Every connected chordal graph
with no $K_4$ has a proper three-coloring.
\end{lemma}

\begin{proof}
We first construct edge differences for any chordal graph $G$
with no $K_4$, whether connected or not. We use the cyclic orientation
constraint on triangles, whereby the direction of one edge determines the
directions of the other two (see
\cite[proof of Lemma~6, p.~8 of the 2005 technical report]{Gurvich2008}).
On the ordered adjacent pairs, take the smallest equivalence relation containing
\[
 (u,v)\sim(v,w)\sim(w,u)
\]
for every ordered listing $u,v,w$ of a triangle. Reversal
$(u,v)\mapsto(v,u)$ preserves the generating relations and hence
induces an involution on the equivalence classes. This involution has
no fixed class.
If an ordered pair were equivalent to its reversal,
a finite chain of these relations would witness this.
The induced subgraph on the finitely many vertices involved
is chordal and contains no $K_4$. By Dirac's simplicial-vertex theorem
\cite{Dirac1961}, as recalled by Fulkerson and Gross
\cite[Section~7, p.~851]{FulkersonGross1965}, we can successively delete
a vertex whose neighbors form a clique. Each remaining induced graph
is chordal. When we restore the vertices in reverse order, each has at
most two already colored neighbors, so the finite graph has a proper
coloring into $\mathbb Z/3\mathbb Z$.
In any triangle the three cyclic differences of such a coloring
are either all $1$ or all $-1$. Hence the differences agree along the
entire chain, whereas reversal changes a nonzero difference
into its negative. This is impossible in $\mathbb Z/3\mathbb Z$.

The orbits of reversal are two-element sets of equivalence classes.
Apply $\mathrm{AC}_2$ to this family of orbits. Define $d(u,v)=1$ if the class
of $(u,v)$ is selected and $d(u,v)=-1$ otherwise, in
$\mathbb Z/3\mathbb Z$. The two directions of an edge receive
opposite values, and the three differences around any triangle
are equal, hence sum to zero. This constructs $d$ on the whole
graph, without requiring connectedness.
Now suppose that $G$ is connected. If it has no vertices,
the empty coloring suffices. Otherwise, the path-sum observation
gives a function with these differences by prescribing color zero
at one vertex.
It is a proper three-coloring since all edge differences are nonzero.
\end{proof}

\begin{lemma}\label{lem:all-chordal}
Assume $\mathrm{AC}_2\wedge\mathrm{AC}_3$.
Every chordal graph with no $K_4$ has a
proper three-coloring, even when it is disconnected.
\end{lemma}

\begin{proof}
Use the equivalence-class construction in the preceding proof
on the whole graph to obtain the function $d$ with values in
$\mathbb Z/3\mathbb Z$. The path-sum observation gives exactly
three solutions on each nonempty connected component, including
singleton components. Apply $\mathrm{AC}_3$ to these solution
sets and take the union of the chosen functions. All edge
differences are nonzero, so the union is a proper three-coloring.
\end{proof}

\begin{lemma}\label{lem:four-chordal}
The following assertions are equivalent over ZF\@.
\begin{enumerate}
\item $\mathrm{AC}_2\wedge\mathrm{AC}_3$ holds.
\item Every chordal graph without a $K_5$ admits a proper
four-coloring.
\end{enumerate}
\end{lemma}

\begin{proof}
Assume $\mathrm{AC}_2\wedge\mathrm{AC}_3$ and let $G$ be a
chordal graph with no $K_5$. On $E(G)$, take the equivalence
relation that is smallest among those equating opposite edges of
each $K_4$.
By \cite[Lemma~3, p.~210]{Szabo2012}, in any three-coloring of the
edges with distinct colors on each triangle, opposite edges of each
$K_4$ have equal colors. This equality propagates along finite chains,
so the coloring is constant on the equivalence classes.
Let $Q$ have these equivalence classes as vertices, joining
two distinct classes if they contain two edges of one triangle
of $G$. Thus $Q$ is a quotient of the anti-Gallai graph
\cite[abstract, p.~179]{Le1996}.
In a finite chordal graph without $K_4$, simplicial elimination shows
that every nontrivial component is a partial $2$-tree. Dur\'an et al.\
announced that partial $2$-tree forests have chordal anti-Gallai
graphs \cite[p.~14]{DuranEtAl2018}.

We claim that the three edges of every triangle of $G$ give
three distinct vertices of $Q$, and that $Q$ has no simple
cycle of length at least four. First suppose that $G$ is finite.
Induct on its number of vertices, starting with the graph having
no vertices. In the nonempty case, Dirac's theorem
\cite[Section~7, p.~851]{FulkersonGross1965} gives a simplicial vertex
$w$. We apply induction to the induced graph without $w$.
The neighbors of $w$ form a clique of size at most three. Restoring
$w$ when it has degree zero leaves the quotient unchanged, and
degree one adds an isolated vertex. For degree
two, the two new edges give two new classes, which form a
triangle with the class of the edge joining the two neighbors.
In these three cases there is no new $K_4$, so no new equivalences
among old edges arise.
If the degree is three, write $a,b,c$ for the neighbors. The only
new $K_4$ equates the new edges with old ones by
\[
 wa\sim bc,\qquad wb\sim ac,\qquad wc\sim ab.
\]
The three old edges have distinct classes by induction. No two
old classes merge, and each new triangle gives the same
three classes as the triangle on $a,b,c$. The inclusion of the old
edges therefore induces an isomorphism between the old and new
quotients. These cases preserve both assertions, since a triangle
attached at just one vertex creates no longer simple cycle.

Before taking the quotient, the degree-three step attaches an octahedral
graph along the triangle of old edges. A cycle crossing such a clique
attachment has a chord, and the octahedral graph has no induced cycle
of length at least five. The other steps add at most a triangle along
one vertex. Thus the finite anti-Gallai graph is odd-hole-free, and the
finite triangle edge-coloring also follows from
\cite[Theorem~6(i), pp.~386--387]{LakshmananBujtasTuza2012}.

For arbitrary $G$, two equivalent edges are linked by a finite
chain of opposite-edge relations in copies of $K_4$.
If two edges of a triangle were equivalent, the finite induced
subgraph containing the triangle and all vertices of such a chain
would contradict the finite assertion. If $Q$ had a finite simple
cycle of length at least four, fix one representative edge of each
class on the cycle. For every adjacency on the cycle, choose a
triangle witnessing it and finite chains of those relations linking
its two witness edges to the chosen representatives. Take the finite
induced subgraph on the vertices of all those triangles, representatives
and copies of $K_4$. The witnessing chains hold in this subgraph,
while edges from distinct global classes cannot become equivalent
there. Its quotient thus contains a simple cycle of the same length,
again a contradiction. Only finitely many witnesses are chosen,
which is possible in ZF.

Thus $Q$ is chordal and contains no $K_4$.
Lemma~\ref{lem:all-chordal} gives a proper three-coloring $\lambda$ of $Q$.
Identify its colors with the nonzero elements of $A=(\mathbb Z/2\mathbb Z)^2$
and define $d$ on the ordered adjacent pairs of $G$ by
\[
 d(u,v)=\lambda([uv])\qquad(uv\in E(G)),
\]
where $[uv]$ is the equivalence class of the edge $uv$.
Since every element of $A$ equals its negative, reversal negates
$d$. The three edge classes of each triangle are mutually
adjacent in $Q$. Their values are the three distinct nonzero
elements of $A$, whose sum is zero.
The path-sum observation gives exactly four $A$-valued solutions
with differences $d$ on each nonempty connected component.
By $\mathrm{AC}_4$, which follows from $\mathrm{AC}_2$, choose one
solution per component. Their union is a proper four-coloring, since
the differences on all edges are nonzero.

Conversely, fix $n\in\{2,3\}$ and a family $(A_i)_{i\in I}$ of
$n$-element sets. Join one new vertex to every vertex of the disjoint
union of the complete graphs on $\{i\}\times A_i$. The resulting graph
is connected. Each cycle lies in one of the cliques of size $n+1$
formed by adding the new vertex, so the graph is chordal and contains
no $K_5$. In a proper four-coloring with a fixed ordered color set,
the vertex of least color in each $\{i\}\times A_i$ gives a choice
from $A_i$, as in Mycielski's complete-graph construction
\cite[p.~126]{Mycielski1961}. Thus the coloring assertion restricted
to connected graphs already implies $\mathrm{AC}_2\wedge\mathrm{AC}_3$.
\end{proof}

We complete the proof of Theorem~\ref{thm:fourfold-main}
after establishing the locally finite ball-cover threshold.

\begin{proposition}\label{prop:triple-upper}
Under $\mathrm{AC}_2$, every family of nonempty open convex subsets
of a real tree has an inclusion-minimal subfamily with the same
union whenever the family has cover order at most three and connected union. Under
$\mathrm{AC}_2\wedge\mathrm{AC}_3$, the connectedness
requirement can be dropped.
\end{proposition}

\begin{proof}
The empty family presents no difficulty, so assume
that the family is nonempty.
By Lemma~\ref{lem:intersection-chordal},
the intersection graph is chordal, contains
no $K_4$, and is connected in the first case.
Apply Lemma~\ref{lem:connected-chordal} or
Lemma~\ref{lem:all-chordal}, respectively.
Each color class consists of pairwise disjoint
members of the original family.  The family
is point-finite because its order is at most
three.  Lemma~\ref{lem:color-deletion}
completes the proof.
\end{proof}

For a nonempty open convex family with connected union, root its
connected intersection graph. The root layer is a singleton. For a finite clique in a layer at positive distance from the root, take a
shortest path from the root to each vertex of the clique. Apply the
clique-number decrease \cite[Lemma~7]{KundgenPelsmajer2008} to the finite
subgraph induced by the union of these paths. At order at most three, the
disjoint union of the subgraphs induced by the layers is a forest. Use
$\mathrm{AC}_2$ to choose one of the two proper colorings with a fixed pair
of colors for each component.
At order at most four, Lemma~\ref{lem:all-chordal} gives a proper three-coloring
of the disjoint union under $\mathrm{AC}_2\wedge\mathrm{AC}_3$.
Use disjoint palettes on even and odd layers and apply
Lemma~\ref{lem:color-deletion}.

\section{Equal-radius ball covers just above the critical diameter}

Given any family of nonempty finite sets, we construct
equal-radius ball covers on trees whose diameters can be
made arbitrarily close to twice the ball radius from above.
Neither the trees nor the covers require prior choices from
the given sets.

Becerra and Thraves Caro preserve the intersection graph of a finite
family of closed balls in a real tree when making the radii equal by
extending the tree
\cite[proof of Theorem~3, p.~7 of arXiv v3]{BecerraThravesCaro2021}.
The subcover relation need not be preserved. On $[0,1]$, the closed
balls $\overline B(1/2,1/2)$ and $\overline B(1,1/4)$ form a cover
whose only minimal subcover consists of the first ball.
Extending the interval at $1$ by $1/4$ and moving the second center
to $5/4$ gives the closed balls $[0,1]$ and $[3/4,5/4]$ in $[0,5/4]$,
both of radius $1/2$.
Both balls are now required, and the diameter exceeds twice the
common radius.

\begin{proposition}\label{prop:near-two}
Fix $r,\varepsilon>0$ and an integer $m\geq2$.
If every locally finite cover of order at most $m$ by open balls
of radius $r$ admits a minimal subcover whenever the ambient
real tree is complete and has diameter at most $(2+\varepsilon)r$,
then $\mathrm{AC}_{\leq m-1}$ holds.
If the same covering assertion holds without a uniform
bound on the cover order, then $\mathrm{AC}_{\mathrm{fin}}$ holds.
Both implications also hold if the covers are required to consist
of closed balls of radius $r$.
\end{proposition}

\begin{proof}
Scale to $r=1$ and fix
\[
 0<\theta<\min\{1/100,\varepsilon/28\}.
\]
Given a family $(A_i)_{i\in I}$ of nonempty finite
sets, assume $I\ne\varnothing$.  For the fixed-order
assertion, assume also $|A_i|\leq m-1$ for every $i$.
Start with a segment of length $1-2\theta$ with endpoints $o$ and $h$,
taking $o$ as the root. For every $i\in I$, attach a segment of length
$4\theta$ from $o$ to $x_i$. For each $a\in A_i$, attach a segment
$[x_i,w_{i,a}]$ of length $1-3\theta$. Let $v_{i,a}$ be its point at
distance $1/2$ from $x_i$. Attach a side segment of length $1/2+\theta$ from
$v_{i,a}$ to $g_{i,a}$, and extend it by a further $3\theta$ to its endpoint
$z_{i,a}$. The interiors of the stated segments are pairwise disjoint. Equip the resulting real tree $T$ with its path
metric. Figure~\ref{fig:near-two-tree} shows the fixed branch and the
segments for one block and one label.

\begin{figure}[htbp]
\centering
\begin{tikzpicture}[x=1.15cm,y=0.72cm,every node/.style={inner sep=2pt}]
  \coordinate (h) at (0,0);
  \coordinate (o) at (1.25,0);
  \coordinate (x) at (2.55,0);
  \coordinate (v) at (4.0,0);
  \coordinate (w) at (5.55,0);
  \coordinate (g) at (5.05,-0.95);
  \coordinate (z) at (6.20,-0.95);
  \draw (h)--(o)--(x)--(v)--(w) (v)--(g)--(z);
  \foreach \vertex in {h,o,x,v,w,g,z} \fill (\vertex) circle (1.25pt);
  \node[above] at (h) {$h$};
  \node[above] at (o) {$o$};
  \node[above] at (x) {$x_i$};
  \node[above] at (v) {$v_{i,a}$};
  \node[above] at (w) {$w_{i,a}$};
  \node[below] at (g) {$g_{i,a}$};
  \node[below] at (z) {$z_{i,a}$};
\end{tikzpicture}
\caption{Segments of the near-$2r$ construction after scaling to $r=1$. Other blocks and labels are omitted. The drawing is schematic.}
\label{fig:near-two-tree}
\end{figure}
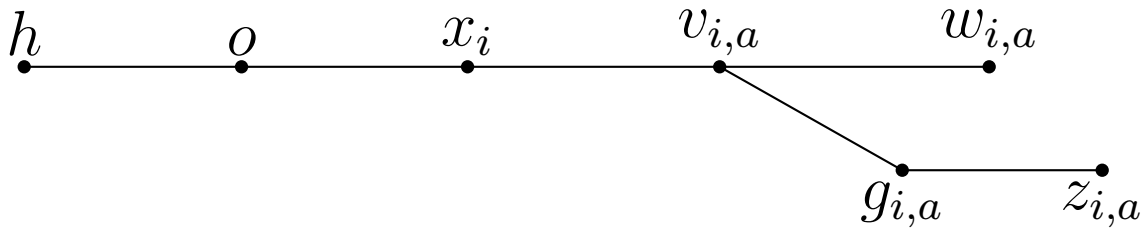

Write $B_*(c,1)$ for the open unit ball at $c$ in the open case
and for the closed unit ball at $c$ in the closed case. Use
\begin{equation}\label{eq:near-two-balls}
 H=B_*(h,1),\qquad W_{i,a}=B_*(w_{i,a},1),
 \qquad G_{i,a}=B_*(g_{i,a},1).
\end{equation}
The distances from $o$ to their centers
and the private markers are
\begin{equation}\label{eq:near-two-depths}
 \begin{array}{c|cccc}
 y&h&w_{i,a}&g_{i,a}&z_{i,a}\\ \hline
 d(o,y)&1-2\theta&1+\theta&1+5\theta&1+8\theta
 \end{array}.
\end{equation}
In particular, the following distances hold for each label,
with the last two formulas referring to distinct labels.
\begin{equation}\label{eq:near-two-marker-distances}
 \begin{gathered}
 d(h,x_i)=1+2\theta,\qquad
 d(w_{i,a},x_i)=1-3\theta,\qquad
 d(g_{i,a},x_i)=1+\theta,\\
 d(w_{i,a},z_{i,a})=1+\theta,\qquad
 d(g_{i,a},z_{i,a})=3\theta,\\
 d(w_{i,b},z_{i,a})=2+\theta,\qquad
 d(g_{i,b},z_{i,a})=2+5\theta
 \quad(a\ne b).
 \end{gathered}
\end{equation}
The distance from $h$ to a marker in block $i$ and the
distances from centers in a distinct block $j$ to that marker are
\[
 \begin{aligned}
 d(h,z_{i,a})&=2+6\theta,\\
 d(w_{j,b},z_{i,a})&=2+9\theta, &
 d(g_{j,b},z_{i,a})&=2+13\theta.
 \end{aligned}
\]
The ball $H$ contains the entire fixed segment.
On the branch $[o,x_i]$, points at depth
less than $2\theta$ lie in $H$, while
points at depth greater than $\theta$
lie in every $W_{i,a}$.  Thus, for every $i\in I$ and $a\in A_i$,
the two balls $H$ and $W_{i,a}$ cover $[o,x_i]$.

Let $t_{i,a}$ be the point at distance $2\theta$ from $x_i$
on the segment $[x_i,w_{i,a}]$. Every $W$-ball of block $i$
contains $[x_i,t_{i,a}]$, since both endpoints are at distance at most
$1-\theta$ from its center. The distances from $g_{i,a}$ to $t_{i,a}$,
$w_{i,a}$, $v_{i,a}$ and $z_{i,a}$ are $1-\theta$, $1-2\theta$,
$1/2+\theta$ and $3\theta$, respectively. These are all less than one.
By convexity, $G_{i,a}$ contains $[t_{i,a},w_{i,a}]$ and
$[v_{i,a},z_{i,a}]$. Thus any subfamily containing $H$, every $G$ and
at least one $W$ from each block covers $T$. In particular, the full family in
\eqref{eq:near-two-balls} covers $T$ since each $A_i$ is nonempty.
The family
\begin{equation}
 \{H\}\cup\{G_{i,a}:i\in I,\ a\in A_i\}
 \cup\{W_{i,f(i)}:i\in I\}
\end{equation}
covers $T$ whenever $f$ is a choice function.

The root $o$ belongs only to $H$.
Each endpoint $z_{i,a}$ belongs to
$G_{i,a}$ alone, by \eqref{eq:near-two-depths},
\eqref{eq:near-two-marker-distances}, and
the distances through the root.
Each $x_i$ belongs precisely to the
balls $W_{i,a}$ for $a\in A_i$.
Consequently a subcover must contain
$H$, every $G$, and at least one
$W$ per block.  If it contains two
$W$ from one block, either can be
removed while keeping all points
covered.  Conversely, a subcover
containing exactly one $W$ per block
is minimal. The points $o$ and $z_{i,a}$ remain private to
their respective balls, and each $x_i$ is private to the
retained $W$-ball of its block.

All the balls in the construction are distinct.
For $a\ne b$,
$w_{i,a}\in W_{i,a}\setminus W_{i,b}$
because
$d(w_{i,a},w_{i,b})=2-6\theta>1$.
The $W$- and $G$-balls indexed by different blocks are disjoint by the
distance calculation below. The private markers distinguish every
$G$ from all other balls, and the root distinguishes $H$ from all
balls of type $W$ or $G$. Hence a
minimal subcover determines a
unique choice function on $(A_i)$.

Different $G$-balls are disjoint from one another
and from $H$.
The $W$-balls from different blocks are pairwise disjoint,
and each is disjoint from every $G$-ball in another block.
The distances between centers in distinct blocks and
from $h$ to the centers of the $G$-balls are
\[
 \begin{aligned}
 d(w_{i,a},w_{j,b})&=2+2\theta, &
 d(w_{i,a},g_{j,b})&=2+6\theta,\\
 d(g_{i,a},g_{j,b})&=2+10\theta, &
 d(h,g_{i,a})&=2+3\theta.
 \end{aligned}
\]
Two distinct $G$ centers in one block are at distance $2+2\theta$.
A point belongs to at most one ball of type $H$ or $G$.
If it belongs to any $W$-balls, they all come from a single block $i$,
so its total multiplicity is at most $1+|A_i|$.
For the fixed-order assertion, the cover order is at most
$m$. The point at depth $3\theta/2$ on $[o,x_i]$ belongs to $H$
and to all $|A_i|$ balls of type $W$ in that block. Thus for every
$i\in I$, the total cover multiplicity $1+|A_i|$ is attained at this point.
In the unrestricted case every point still belongs to finitely
many members, and the multiplicities are unbounded if the sizes
of the label sets are unbounded.

Every point lies within $1+8\theta$ of $o$. Since $I$ and each $A_i$ are
nonempty, there is a pair $h,z_{i,a}$ at distance $2+6\theta$. Thus
$2<\operatorname{diam}(T)\leq2+16\theta<2+\varepsilon$.
The tree is also complete with respect to Cauchy filters.
To see this, let $\mathcal F$ be a Cauchy filter on $T$.
If $o$ is a cluster point, the filter converges to $o$.
Otherwise, some $F_0\in\mathcal F$ is disjoint
from $B(o,\delta)$ for a $\delta>0$.
Take $F_1\in\mathcal F$ with diameter less than
$\delta/2$ and fix one $x\in F_0\cap F_1$.
Points of $F_0$ in different components of $T\setminus\{o\}$
are at distance at least $2\delta$, since the segment joining them
passes through $o$. Hence $F_0\cap F_1$ lies in the component $C$
containing $x$. The set $K=C\cup\{o\}$ is compact. It is either the
fixed segment $[o,h]$ or a finite union of compact segments belonging
to a block, since each label set $A_i$ is finite. As $F_0\cap F_1\subseteq K$,
upward closure gives $K\in\mathcal F$. The family
$\{\overline{K\cap F}^{\,K}:F\in\mathcal F\}$ has the finite-intersection
property, so compactness supplies a cluster point of $\mathcal F$,
to which the Cauchy filter converges.
This argument does not require countable choice.

By \eqref{eq:near-two-depths}, the centers of the $W$- and $G$-balls are at distance at
least $1+\theta$ from $o$. The triangle inequality therefore shows
that $B(o,\theta)$ meets none of these unit balls. By convexity,
each is contained in the component of $T\setminus\{o\}$ that contains
its center.
For $x\ne o$, a neighborhood of radius less than $d(o,x)$ stays
in the component containing $x$. It therefore meets balls from at
most one finite block, apart from possibly $H$.
Thus the cover is locally finite in both cases. Rescale by $r$.
\end{proof}

Although the ball cover is locally finite, its
intersection graph need not be locally finite. If $I$ is infinite,
$H$ meets every $W_{i,a}$, since
$d(h,w_{i,a})=2-\theta<2$. The map $W_{i,a}\mapsto i$
from these neighbors onto $I$ shows that $H$ has infinitely
many neighbors. Hence the intersection graph is not locally
finite, so Banerjee's vertex-ordering result under
$\mathrm{CAC}_{\mathrm{fin}}$ for locally finite connected
chordal graphs \cite[Proposition~3.8, p.~148]{Banerjee2023} does not
apply directly in this case.

\section{Upper bounds for locally finite convex families}

For an integer $m\geq2$, $\mathrm{AC}_{\leq m-1}$ suffices to obtain minimal
subcovers of locally finite open convex covers and locally finite closed
convex covers of order at most $m$ on arbitrary real trees. Under
$\mathrm{AC}_{\mathrm{fin}}$, the result extends to locally finite families
of nonempty convex subsets, with no uniform order bound or requirement that
the union be the whole tree.

For a nonempty closed convex subset $C$ of a real tree with root $o$,
there is a unique nearest point of $C$ to $o$, lying on every arc
$[o,x]$ for $x\in C$ \cite[Section~2.4, p.~1435]{Guirardel2004}. This follows in ZF
because the intersection of the compact arc $[o,x]$ with $C$ is a
closed terminal subarc. For $x,y\in C$, the median of $o,x,y$ lies in
$C$, so these terminal subarcs begin at the same point on the common
initial arc. Their common first point is the required projection.

Let $U$ be a convex subset of a real tree $T$. If $z$ lies strictly between
$x,y\in\overline U$, choose $u,v\in U$ with $d(u,x)<d(x,z)$ and
$d(v,y)<d(y,z)$. Then $u$ and $v$ lie in different components of
$T\setminus\{z\}$, so
$z\in[u,v]\subseteq U$. Thus $\overline U$ is convex, and
$(q,x]\subseteq U$ whenever $q\in\overline U$ and $x\in U$.
For the endpoint formulation for dense subtrees, see
\cite[longer version, Lemma~3(ii), p.~7]{ChiswellMullerSchlagePuchta2008}.

\begin{lemma}\label{lem:gate}
Let $T$ be a real tree with a root $o$ and
$\mathcal U$ a locally finite family of
nonempty convex subsets of $T$.
For every $U\in\mathcal U$ there is a unique nearest point
$g_U\in\overline U$ to $o$, called the gate of $U$, and
$g_U\in[o,x]$ for every $x\in U$. The set
$D=\{g_U:U\in\mathcal U\}$ is locally finite,
each fiber $\{U\in\mathcal U:g_U=g\}$ for $g\in D$ is finite, and
\begin{equation}
 \ell(g)=|D\cap[o,g]|
\end{equation}
is a positive integer for every $g\in D$.
If two members intersect and have different
gates, those gates have different levels.
\end{lemma}

\begin{proof}
Apply the projection property to the closed convex set $\overline U$
for each $U\in\mathcal U$. If an open neighborhood of $p\in T$ meets only finitely
many members of $\mathcal U$, it can contain gates
only of those members, since $g_U\in\overline U$.
Thus $D$ is locally finite and each fiber is finite.
For $g\in D$, the open subsets of $T$ meeting $D$ in finitely
many points cover the compact segment $[o,g]$. A finite
subcover of this segment shows that $D\cap[o,g]$ is finite. If $U\cap V$ contains $x$,
both gates lie on $[o,x]$ and
are therefore comparable.
When the gates differ, the one farther from the root
has a strictly larger level, since both gates belong to $D$.
\end{proof}

For finite subtree representations, greedy coloring from the root uses
as many colors as a largest clique has vertices
\cite[proof of Theorem~5, p.~13]{BouchezDarteRastello2006}.
We use the levels of the gates to order the coloring stages. The
simultaneous choices then concern orders on finite groups of cover members.

\begin{proposition}\label{prop:local-convex}
Fix an integer $m\geq2$ and assume
$\mathrm{AC}_{\leq m-1}$.
Every locally finite open convex cover of order at most $m$
on any real tree has a minimal subcover.
The same holds for every locally finite closed convex cover
of order at most $m$.
Under $\mathrm{AC}_{\mathrm{fin}}$, every locally finite family of
nonempty geodesically convex subsets of a real tree has an
inclusion-minimal subfamily with the same union.
\end{proposition}

\begin{proof}
First suppose $\mathcal U$ is a locally finite open convex cover
of order at most $m$ on a nonempty real tree $T$. Fix a root $o$
and use the gates $g_U$, their set $D$, and the levels $\ell$ from
Lemma~\ref{lem:gate} for this root. First consider the members that
contain $o$. They form a finite set by local finiteness. Fix a linear order
on this set, which requires no choice axiom.
They all have gate $o$. Since $\mathcal U$ covers $T$, at least one
member contains $o$. Thus $o\in D$, and every other gate has level at
least two.

For any other member $U$, we have $g_U\notin U$.
This holds if $g_U=o$, since $o\notin U$.
If $g_U\ne o$ and $g_U\in U$, openness would give a point of $U$
on $[o,g_U]$ closer to $o$, contradicting the definition of the gate.
By convexity, $U$ is contained in a single component of
$T\setminus\{g_U\}$.
For $g\in D$ and each component $C$ of $T\setminus\{g\}$, put
\begin{equation}
 A_{g,C}=\{U\in\mathcal U:g_U=g,\quad
                 g\notin U,\quad U\subseteq C\}.
\end{equation}
Each $A_{g,C}$ is finite by Lemma~\ref{lem:gate}. The nonempty groups
partition the members not containing $o$. For a fixed nonempty
$A_{g,C}$, choose one point in each of its finitely many members,
which is possible in ZF. The arcs from $g$ to these finitely many
points share an initial segment of positive
length, since the points lie in the same component $C$.
The segment observation before Lemma~\ref{lem:gate} shows that
the common initial segment apart from $g$ is contained in every member
of $A_{g,C}$.
Let $P_g=\{U\in\mathcal U:g\in U\}$. This is a finite nonempty
set since $\mathcal U$ covers $T$ and is locally finite. By openness,
a sufficiently short part of the common initial segment is contained
in every member of $P_g$ as well. As $P_g$ and $A_{g,C}$ are disjoint,
the cover-order bound gives
$|P_g|+|A_{g,C}|\leq m$ and hence $|A_{g,C}|\leq m-1$.

Apply $\mathrm{AC}_{\leq m-1}$ at each
round to the family of all nonempty residual groups and delete the
chosen element from each group. At most $m-1$ rounds suffice. The
sequence of chosen elements gives a linear order on each group.

First color the members containing $o$ in their fixed order,
using the first available color from $\{0,\ldots,m-1\}$ each time.
Then proceed through the positive integer gate levels. For a group
$A_{g,C}$, the colors of the members of $P_g$ have already been assigned.
For $g=o$, the members of $P_o$ received their colors in the initial
step. For $g\ne o$, openness puts the gate of every member of $P_g$
in $[o,g)$, at a smaller gate level. If a member $V$ with gate $h$
at a smaller level meets a member of $A_{g,C}$ at $x$, both gates
lie on $[o,x]$ and $h$ precedes $g$. By the same segment observation,
$(h,x]\subseteq V$, so $g\in V$.
Thus only the colors of $P_g$ need to be excluded when coloring
$A_{g,C}$. Assign its members the first $|A_{g,C}|$ available colors
in their chosen order, which is possible by the displayed bound.
Members of different groups at the same level are disjoint,
whether their gates differ or their components at the same gate differ. This recursion gives a proper
$m$-coloring, using no choice beyond the orders already fixed.
Lemma~\ref{lem:color-deletion} gives the required minimal subcover.

For a nonempty locally finite closed convex cover, fix a root $o$
and use the gates and levels of Lemma~\ref{lem:gate}. Every member
contains its gate. Fix a gate $g\ne o$. A neighborhood of $g$ meets only
finitely many members, and they cover a terminal part of $[o,g]$.
At least one of these members contains points strictly before $g$
arbitrarily close to $g$, since there are only finitely many members
in the neighborhood. It contains $g$ by closedness, and its gate
precedes $g$. Consequently at most $m-1$ members have gate $g$.
Order these fibers using $\mathrm{AC}_{\leq m-1}$ as above, and fix
a linear order on the finite root fiber. When a member with a
gate at a smaller level meets a member with gate $g$, both gates
lie on the root arc to an intersection point. The arc from the
smaller-level gate to that point contains $g$. Hence the member with the earlier gate is one of the previously colored
members containing $g$. Together with the current fiber, these previously
colored members number at most $m$. Color the current
fiber greedily from the unused colors at $g$. Different gates of
the same level give disjoint members as before. The resulting
proper $m$-coloring gives a minimal subcover by
Lemma~\ref{lem:color-deletion}.

For the last assertion, assume $\mathrm{AC}_{\mathrm{fin}}$ and let
$\mathcal U$ be a locally finite convex family. If it is nonempty,
fix a root and apply Lemma~\ref{lem:gate}. The sets of linear orders
on the gate fibers are nonempty and finite. Use $\mathrm{AC}_{\mathrm{fin}}$
to choose one order on each fiber, and let $j(U)$ be the rank of $U$
in its fiber, starting at zero. Give $U$ the ordinal color
$\omega\cdot\ell(g_U)+j(U)$, which is less than $\omega^2$.
Two distinct members with the same color have different gates at
the same level and are disjoint by Lemma~\ref{lem:gate}.
Local finiteness gives point-finiteness, so Lemma~\ref{lem:color-deletion}
gives a minimal subfamily with the same union. For an empty union,
the empty subfamily suffices.
\end{proof}

\begin{proof}[Proof of Theorem~\ref{thm:ball-main}]
Proposition~\ref{prop:local-convex}
gives the implication from the first to the second statement.
The second implies the third since open metric balls in
real trees are convex. For the given $m$,
the third implies the first by Proposition~\ref{prop:near-two}.
\end{proof}

\begin{proof}[Proof of Theorem~\ref{thm:ball-unbounded}]
The last assertion of Proposition~\ref{prop:local-convex}
gives the implication from the first statement to the second.
The second implies the third because metric balls in real
trees are convex. By the second assertion of
Proposition~\ref{prop:near-two}, the third implies the first.
\end{proof}

The locally finite threshold supplies the remaining
implication in Theorem~\ref{thm:fourfold-main}.

\begin{proof}[Proof of Theorem~\ref{thm:fourfold-main}]
Assume $\mathrm{AC}_2\wedge\mathrm{AC}_3$ and let
$\mathcal U$ be any family as in the second assertion.
By Lemma~\ref{lem:intersection-chordal}, its
intersection graph is chordal and contains no $K_5$.
Lemma~\ref{lem:four-chordal} gives a proper four-coloring, so
members of each color are pairwise disjoint. The family is point-finite
by the order bound, and Lemma~\ref{lem:color-deletion} supplies an
inclusion-minimal subfamily with the same union.
The second assertion implies the third. For a nonempty tree, the third
implies the fourth because open metric balls are convex and the tree is
connected. The empty tree has the empty subcover.
For the converse, the fourth assertion implies
$\mathrm{AC}_{\le3}$ by
Theorem~\ref{thm:ball-main} with $m=4$.
This is equivalent to
$\mathrm{AC}_2\wedge\mathrm{AC}_3$ in ZF\@.
The necessity constructions in the latter theorem
also give the stated geometric restrictions.
\end{proof}

\section{Convex families with arbitrary unions}

It remains to prove necessity in Theorem~\ref{thm:triple-main}.
The equal-radius ball construction supplies the two-element case.
For triples, we use a convex-set construction with the same pair
incidences as in Erd\H{o}s and Soukup's choice argument
\cite[proof of Theorem~4.4, p.~160]{ErdosSoukup2007}.
Tamir's example exhibits this incidence pattern for three paths and their endpoints
\cite[Example~1, pp.~363--364]{Tamir1983}.

\begin{proposition}\label{prop:convex-triples}
Fix an integer $k\geq3$. Suppose every locally finite open convex
family of order at most $k$ on a bounded complete real tree has
an inclusion-minimal subfamily with the same union. Then
$\mathrm{AC}_k$ holds.
\end{proposition}

\begin{proof}
Given a family $(A_i)_{i\in I}$
of $k$-element sets, construct
a rooted real tree $T$ as follows.
For each $i$, attach to a
common root $o$ a segment of
length two ending at $b_i$.
For every unordered pair
$e\in[A_i]^2$ attach at $b_i$
a segment of length one
ending at $p_{i,e}$.
Let $x_i$ be the midpoint
of $[o,b_i]$.

For $a\in A_i$, let $U_{i,a}$ consist of
the trunk $(x_i,b_i]$, the points of each pair arm
$[b_i,p_{i,e}]$ at distance less than $1/2$
from $b_i$, and the rest of that arm if $a\in e$.
These sets are open in the
real tree and geodesically
convex.  They are distinct,
because for $a\ne b$
one can take
$c\in A_i\setminus\{a,b\}$
and examine $p_{i,\{a,c\}}$.
Each point of $(x_i,b_i]$ belongs to all $k$
members of its block. Members from different
blocks are disjoint, so the cover order is at
most $k$.
The family is locally finite
because the blocks are
separated from $o$ and
each block is finite.
Each component of $T\setminus\{o\}$ together with $o$
is a finite union of compact segments, so the Cauchy-filter
argument in Proposition~\ref{prop:near-two} proves completeness
of this tree as well.
Its diameter is at most six.

Let $\mathcal U=\{U_{i,a}:i\in I,\ a\in A_i\}$ and put $Y=\bigcup\mathcal U$.
For an arbitrary subfamily $\mathcal V\subseteq\mathcal U$, put
$S_i=\{a\in A_i:U_{i,a}\in\mathcal V\}$ for each $i\in I$.
The endpoint $p_{i,\{a,b\}}$ belongs to exactly $U_{i,a}$ and $U_{i,b}$,
so if $\bigcup\mathcal V=Y$, then each $S_i$ meets every pair in $A_i$.
Conversely, suppose each $S_i$ meets every pair in $A_i$. Then each $S_i$
is nonempty. Any retained member of block $i$ covers the common trunk
and the initial part of every pair arm. For each pair, at least one retained
member covers its entire arm. Hence $\bigcup\mathcal V=Y$.

For a nonempty set $A$, a subset $S\subseteq A$ meets every two-element
subset of $A$ exactly when $A\setminus S$ has at most one element.
Such an $S$ is inclusion-minimal with this property exactly when
$A\setminus S$ is a singleton. The full set can lose one element,
whereas omitting a second element misses a pair. As the blocks are
disjoint, a minimal subfamily with union $Y$ therefore omits one label
per block. For an omitted label $a$, each retained member $U_{i,b}$
has the private point $p_{i,\{a,b\}}$. The omitted labels give a choice
function for $(A_i)_{i\in I}$.
\end{proof}

The pair incidences of three labels in a block cannot be realized by
three balls in a real tree. For closed balls, this follows from Tamir's
incidence theorem by restricting to the finite tree network spanned
by the centers and marked points and taking singletons as the second family
\cite[Theorem~1 and Corollary~1, pp.~364--365]{Tamir1983}.
For a direct proof, suppose there are three balls $U_a,U_b,U_c$ and
points $p_{ab},p_{bc},p_{ca}$, each in exactly the two balls named
by its subscript. For these three points,
replace any open ball by a slightly smaller closed ball with the same
trace, retaining the center. The median $z$ of the points lies in
all three closed balls by convexity. Among the three balls, take
one with the smallest value of $R-d(c,z)$, where $c$ and $R$ are its
center and radius. At least one of the two marked points $p$ in this
ball satisfies $z\in[c,p]$. Thus $d(z,p)\leq R-d(c,z)$.
By the triangle inequality and the minimality of this value, $p$
belongs to the other two balls as well, a contradiction.
This obstruction applies even when the radii are different.

\begin{proof}[Proof of Theorem~\ref{thm:triple-main}]
The sufficient conditions
are established in
Proposition~\ref{prop:triple-upper}.
For the connected case,
Proposition~\ref{prop:near-two} with $m=3$ gives the
necessity of $\mathrm{AC}_2$.
Its cover consists of
open balls and has the
entire real tree as
its connected union.
For arbitrary unions,
the same construction
gives $\mathrm{AC}_2$,
while
Proposition~\ref{prop:convex-triples}
gives
$\mathrm{AC}_3$.
All lower-bound examples
are locally finite on
bounded complete trees.
\end{proof}

The following consequence makes explicit the role of openness in the
connected case of Theorem~\ref{thm:triple-main}.

\begin{corollary}\label{cor:one-closed}
Over ZF, the following assertion is equivalent to
$\mathrm{AC}_2\wedge\mathrm{AC}_3$. Every family of nonempty
geodesically convex subsets of a real tree has an inclusion-minimal
subfamily with the same union whenever the family has connected union
and cover order at most three. Among these families, it suffices to
consider locally finite covers of bounded complete real trees in which
at most one member fails to be open.
\end{corollary}

\begin{proof}
Sufficiency follows from Theorem~\ref{thm:fourfold-main}. In the
construction for Proposition~\ref{prop:convex-triples} with $k=3$,
adjoin the closed ball $\overline B(o,1)$, which fills the initial part
of every trunk up to $x_i$. It is disjoint from all $U_{i,a}$ and contains
the root. The family now covers $T$, is locally finite, and has order at
most three. If the family of three-element sets is nonempty, the cover has a disconnected
intersection graph but connected union $T$.
Every minimal subcover contains the closed ball and omits
exactly one label per block, giving $\mathrm{AC}_3$. For $\mathrm{AC}_2$,
use the all-open ball covers in Proposition~\ref{prop:near-two} with
$m=3$.
\end{proof}

\begin{theorem}\label{thm:local-convex-mixed}
Fix an integer $m\geq2$. The following are equivalent over ZF\@.
\begin{enumerate}
\item $\mathrm{AC}_{\leq m}$ holds.
\item Every locally finite family of nonempty geodesically convex
subsets of a real tree has an inclusion-minimal subfamily with the
same union whenever the family has cover order at most $m$.
\item Every locally finite cover of order at most $m$ of a bounded
complete real tree by nonempty geodesically convex sets has a
minimal subcover.
\end{enumerate}
\end{theorem}

\begin{proof}
Assume $\mathrm{AC}_{\leq m}$. For a nonempty family in the second
assertion, use the gates and levels of Lemma~\ref{lem:gate}.
For each gate $g$, partition the members with that gate into those
containing $g$ and, for each component $C$ of $T\setminus\{g\}$,
those contained in $C$.
Each member belongs to exactly one such group. The first group has
at most $m$ members since they all contain $g$. For each other nonempty
group associated with a component $C$, the common-segment argument in
Proposition~\ref{prop:local-convex} gives $z\in C$ with $(g,z]\subseteq U$ for every
member $U$ of the group. It uses convexity and $g\in\overline U$.
These other groups also have at most $m$ members.

As in Proposition~\ref{prop:local-convex}, $m$ successive
applications of $\mathrm{AC}_{\leq m}$ order every nonempty group.
For a member $U$ with gate $g$ and rank $j$ in its group (starting at zero),
use the ordinal color $\omega\cdot\ell(g)+j$ if $g\in U$ and
$\omega\cdot\ell(g)+m+j$ otherwise. All these colors lie below $\omega^2$.
Distinct members of the same color with different gates are
disjoint by Lemma~\ref{lem:gate}, since their gates have the same level. At
the same gate $g$, two distinct members of the same color lie in different
components of $T\setminus\{g\}$ and are again disjoint. Apply
Lemma~\ref{lem:color-deletion} to obtain an inclusion-minimal
subfamily with the same union. The second assertion implies the third.

For the converse, to obtain $\mathrm{AC}_k$ for each $3\leq k\leq m$,
adjoin $\overline B(o,1)$ to the $k$-label construction in
Proposition~\ref{prop:convex-triples}, as in Corollary~\ref{cor:one-closed}.
This gives a locally finite cover of order at most $k$ on a bounded
complete tree. A minimal subcover gives a choice from each given set by
its unique omitted label.

To obtain $\mathrm{AC}_2$, let $(A_i)_{i\in I}$ be a family of
pairs. Attach a trunk of length two from the root $o$ to $b_i$
for each $i$, and an arm of length one from $b_i$ to $p_{i,a}$
for each $a\in A_i$. The resulting tree is bounded and complete by
the same compact-branch argument as in Proposition~\ref{prop:convex-triples}.
Use the open ball $H=B(o,2)$ and, for every arm, the open ball
$G_{i,a}=B(p_{i,a},1)$ and the closed ball $W_{i,a}$ of radius $1/4$
centered at distance $1/4$ from $b_i$ along that arm.
The ball $G_{i,a}$ is the arm without $b_i$, and $W_{i,a}$
consists of the first closed half of the arm. These are distinct
members of a locally finite cover of order at most two. The hub
$H$ covers each trunk except for its endpoint $b_i$, and both
$W$-balls in block $i$ contain $b_i$. The root is private to $H$, and each tip $p_{i,a}$ is private to $G_{i,a}$.
At least one of the two $W$-balls at each $b_i$ must be retained. If both
are retained, either may be deleted since the $G$-balls cover the arms apart
from $b_i$. Thus a minimal subcover contains exactly one $W_{i,a}$ for each
$i\in I$. The corresponding labels $a\in A_i$ define a choice function.
\end{proof}

\section{Convexity, connectedness, and cover order}

Any family of nonempty open connected sets has a least subfamily
with the same union in ZF whenever the family has cover order at most two.
On a connected ambient space, the same holds for open covers
even when the members are disconnected. If arbitrary open sets replace
open convex sets in either part of Theorem~\ref{thm:triple-main}, the
existence of an inclusion-minimal subfamily with the same union
at order at most three is equivalent to full choice.
Proposition~\ref{prop:open-three-ac} proves necessity even for
locally finite open covers of complete real trees.

\begin{proposition}\label{prop:order-two}
In ZF, a topological space $X$ is connected if and only if
every open cover of $X$ of order at most two has a least
subcover under inclusion. For connected $X$, this subcover
consists precisely of the members with private points
and is therefore the unique minimal subcover.
A family of nonempty open subsets with cover order at most two has a
least subfamily with the same union if and only if its members without
private points are pairwise disjoint. In
particular, this holds whenever every member without a private point
is connected.
\end{proposition}

\begin{proof}
Let $\mathcal U$ be a family as in the proposition, with union $Y$,
and let $\mathcal F$ consist of its members with private points.
Every such member belongs to every subfamily with union $Y$. Each
member outside $\mathcal F$ can be deleted from $\mathcal U$ while
preserving $Y$, so a least subfamily, if it exists, must equal
$\mathcal F$. By the order bound, $\mathcal F$ covers $Y$ precisely
when no two members outside $\mathcal F$ intersect.

If distinct $U,V$ outside $\mathcal F$ intersect, then
\[
 U\cap V=Y\setminus\bigcup(\mathcal U\setminus\{U,V\}).
\]
No third member meets the intersection. Any point of $Y$
outside the intersection that lies in $U$ or $V$ must also belong to
another member because neither $U$ nor $V$ has a private point.
Thus $U\cap V$ is nonempty and both open and closed in $Y$.
If $Y$ is connected, this would give $U\cap V=Y$ and hence $U=V$,
a contradiction. Therefore $\mathcal F$ is the least subfamily in
this case, and in particular is the unique minimal subfamily.
Conversely, if $X=A\cup B$ is a separation into nonempty open sets,
the cover $\{A,B,X\}$ has order two, and both $\{X\}$ and $\{A,B\}$
are minimal. A least subcover would have to be contained in both and
would therefore be empty.

Suppose instead that each member outside $\mathcal F$ is connected.
For such a member $U$, the nonempty sets $U\cap V$, for
$V\in\mathcal U\setminus\{U\}$, partition $U$ into relatively open
sets. Consequently $U$ is contained in one such $V$. If $V$ also
has no private point, the same argument gives $V\subseteq U$, since
$V$ meets $U$. This contradicts distinctness. Hence each member
outside $\mathcal F$ lies in a member of $\mathcal F$, and $\mathcal F$
has union $Y$.
\end{proof}

A locally finite family of nonempty closed connected sets also has a
least subfamily with the same union in ZF if the family has cover
order at most two.
The same partition of a member without a private point now consists of
relatively closed sets. Each part also has relatively closed complement
because a locally finite union of closed sets is closed. The preceding
connectedness argument therefore shows that the member is contained in one
with a private point.

The preceding proposition characterizes connectedness of a space
by the existence of a least subcover for every open cover of order at
most two. If a convex family in a real tree has cover order at most
two and the subfamily of all nonopen members is well-orderable, then
there is again an inclusion-minimal subfamily with the same union in ZF.
By Lemma~\ref{lem:intersection-chordal}, the intersection graph is a forest.
Fix a well-order of the nonopen members. In each graph component containing
a nonopen member, take the least such member as the root and color by the
parity of graph distance from it. Apply Lemma~\ref{lem:color-deletion} to
the subfamily consisting of all members in these rooted components to obtain
an inclusion-minimal subfamily with the same union. The remaining members
are open and connected, so the proposition gives a least subfamily with
their union. Since the two unions are disjoint, combining the subfamilies
preserves minimality. Even with exactly one nonopen member, a least
subfamily with the same union need not exist. In $T=[0,2]$ the family
$\{T,[0,1],(1,2]\}$ has two minimal subcovers, $\{T\}$ and
$\{[0,1],(1,2]\}$.

In discrete spaces, minimal subcovers can encode arbitrary choices.
The following equivalence answers the question of whether the
minimal-subcover assertion for point-finite open covers implies choice for
finite sets \cite[Section~4, Open question~2]{Tachtsis2025}.

\begin{proposition}\label{prop:pointfinite-ac}
Over ZF, the following statements are equivalent.
\begin{enumerate}
\item The axiom of choice holds.
\item Every point-finite open cover of every topological
space has a minimal subcover.
\item Every open cover of a discrete metrizable space in
which each point belongs to exactly two distinct members
has a minimal subcover.
\end{enumerate}
\end{proposition}

\begin{proof}
Under the axiom of choice, well-order any point-finite
open cover and use its ordinal indices as distinct colors.
Lemma~\ref{lem:color-deletion} gives a minimal subcover,
proving the first implication. The same conclusion follows from Klim\'o's
result for point-finite families of sets, as stated by Banakh and van der Zypen
\cite[Proposition~3.4(1), p.~3046]{BanakhVanDerZypen2019}.
Tachtsis proves the open-cover assertion under the Well-Ordering Theorem in ZFA
\cite[Theorem~4.1]{Tachtsis2025}.
The second implication follows because an exactly twofold
cover is point-finite.

For the converse, let $(A_i)_{i\in I}$ be an arbitrary
family of nonempty sets and put
\[
 B_i=A_i\times\{0,1,2\},\qquad
 X=\{(i,e):i\in I,\ e\in[B_i]^2\}.
\]
Give $X$ the discrete topology, metrized by the distance
one between distinct points. For each $i\in I$ and
$b\in B_i$, set
\[
 U_{i,b}=\{(i,e):e\in[B_i]^2,\ b\in e\}.
\]
The family $\mathcal U=\{U_{i,b}:i\in I,\ b\in B_i\}$
is an open cover of $X$ in which each point belongs
to exactly two members. Its members are distinct, since every $B_i$
has at least three elements.

Let $\mathcal V\subseteq\mathcal U$ be a minimal subcover,
and write $S_i=\{b\in B_i:U_{i,b}\in\mathcal V\}$.
Each $U_{i,b}$ lies in the $i$-th part of $X$, so each $S_i$ is
inclusion-minimal among the subsets of $B_i$ meeting every pair.
The pair argument in the proof of
Proposition~\ref{prop:convex-triples} gives $B_i\setminus S_i=\{b_i\}$
for every $i$. The first coordinate of $b_i$ belongs
to $A_i$, and these coordinates form a choice function.
\end{proof}

Given the minimal subcover in the preceding proof, each $S_i$ is a
minimal vertex cover of the complete graph on $B_i$, so $B_i\setminus S_i$
is a maximal independent set
\cite[proof of Proposition~3.3(2), p.~5 of arXiv version~3]{BanerjeeMolnarGopaulsingh2024}. The set of pairs $(i,b)$ with
$b\in B_i\setminus S_i$ is a maximal independent set in the disjoint
union of the complete graphs on $\{i\}\times B_i$. This is the
maximal-independent-set construction underlying
\cite[Theorem~7, pp.~94--95]{Spanring2014}, with the related maximal-clique
formulation in \cite[Theorems~2.4 and~6.3.2, pp.~13 and~123]{Friedman2011}.
The open-cover formulation takes graph edges as points
and the incident-edge sets as cover members.
Erd\H{o}s and Soukup use the same incidences between pairs and
their endpoints to extract a choice function from a splitting of
a maximal antichain \cite[proof of Theorem~4.4, p.~160]{ErdosSoukup2007}.
Two is the least cover order at which this universal assertion
requires choice. A cover of order at most one consists of pairwise
disjoint nonempty members and is itself minimal.

\begin{proposition}\label{prop:open-three-ac}
Over ZF, the axiom of choice is equivalent to the assertion
that every locally finite open cover of a complete real tree
admits a minimal subcover whenever its order is at most three.
The members of these covers need not be connected.
\end{proposition}

\begin{proof}
The forward implication follows from
Proposition~\ref{prop:pointfinite-ac}.

For the converse, let $(A_i)_{i\in I}$ be an arbitrary family
of nonempty sets, and put
\[
 B_i=A_i\times\{0,1,2\},\qquad
 X=\{(i,e):i\in I,\ e\in[B_i]^2\}.
\]
Form the metric star
\[
 T=\{o\}\cup\bigl(X\times(0,1]\bigr),
\]
where $o$ is distinct from all pairs in $X\times(0,1]$.
Each arm has length one and distinct arms meet at $o$.
This is a complete real tree by the same Cauchy-filter argument
as in Proposition~\ref{prop:near-two}, since adjoining $o$ to
any component of $T\setminus\{o\}$ gives a compact segment.
Define
\[
 \begin{split}
 H&=\{o\}\cup\bigl(X\times(0,2/3)\bigr),\\
 W_{i,b}&=\{((i,e),t):e\in[B_i]^2,\ b\in e,
                                  \ 1/3<t\leq1\}.
 \end{split}
\]
The family $\{H\}\cup\{W_{i,b}:i\in I,\ b\in B_i\}$
is an open cover. The sets $W_{i,b}$ from different blocks lie on disjoint collections of
arms. Within each block, distinct labels give distinct sets because
$|B_i|\geq3$. Each point lies in at most three members.
The family is locally finite, since a neighborhood of $o$
meets only $H$, while away from $o$ a sufficiently small
neighborhood lies on one arm and meets at most two $W$-sets
in addition to possibly meeting $H$.

The root is private to $H$, so every subcover contains $H$. The tip of the
arm indexed by $(i,\{b,c\})$ belongs only to $W_{i,b}$ and $W_{i,c}$.
Thus the selected labels must meet every pair in each $B_i$.
Conversely, if the selected labels meet every pair, the selected
$W$-sets cover each arm above depth $1/3$, and $H$ covers the rest.
Thus a minimal subcover of $T$ consists of $H$ and sets $W_{i,b}$
corresponding under $W_{i,b}\mapsto U_{i,b}$ to a minimal subcover of the
discrete space in the proof of Proposition~\ref{prop:pointfinite-ac}. The
same argument gives a choice function for $(A_i)_{i\in I}$.
\end{proof}

\begin{corollary}\label{cor:strict}
If ZF is consistent, so is ZF together with $\mathrm{AC}_2$ and the
failure of $\mathrm{AC}_3$. In a model with $\mathrm{AC}_2$ and
without $\mathrm{AC}_3$, every family of nonempty open convex
subsets of a real tree has an inclusion-minimal subfamily with the
same union whenever the family has connected union and cover order
at most three. Some locally finite family of nonempty open convex
subsets of a bounded complete real tree has cover order at most three
and has no inclusion-minimal subfamily with the same union. Hence, if ZF is
consistent, the two minimal-subfamily assertions in
Theorem~\ref{thm:triple-main} are not equivalent over ZF\@.
\end{corollary}

\begin{proof}
Jech establishes the relative consistency of
$\mathrm{AC}_2$ with the failure of $\mathrm{AC}_3$
\cite[Example~7.13, pp.~108--109]{Jech1973}.
Apply
Theorem~\ref{thm:triple-main}
and
Proposition~\ref{prop:convex-triples}.
\end{proof}

\begin{corollary}\label{cor:local-arbitrary}
Fix an integer $m\geq3$. The following are equivalent over ZF\@.
\begin{enumerate}
\item $\mathrm{AC}_{\leq m}$ holds.
\item Every locally finite family of nonempty open convex
subsets of any real tree has an inclusion-minimal
subfamily with the same union whenever the family's
cover order is at most $m$.
\end{enumerate}
At order at most two, every such family has a least subfamily
with the same union in ZF, even without local finiteness.
\end{corollary}

\begin{proof}
Theorem~\ref{thm:local-convex-mixed} gives sufficiency. Conversely,
the assertion includes the locally finite ball covers of order at
most three in Proposition~\ref{prop:near-two}, so it implies
$\mathrm{AC}_2$. For every integer $k$ with $3\leq k\leq m$,
Proposition~\ref{prop:convex-triples} gives $\mathrm{AC}_k$.
As $\mathrm{AC}_1$ holds in ZF, these principles give
$\mathrm{AC}_{\leq m}$. For the last assertion use
Proposition~\ref{prop:order-two}, since the open convex members
are connected.
\end{proof}

For locally finite open convex families with connected union and cover
order at most an integer $m\geq2$, Theorem~\ref{thm:ball-main} gives the exact
strength $\mathrm{AC}_{\leq m-1}$. Sufficiency follows by viewing the union as a real
tree with the restricted metric, and necessity from covers of entire trees. For locally finite open convex families of order at most $m\geq3$, with no
connectedness requirement on the union, the strength is $\mathrm{AC}_{\leq
m}$ by Corollary~\ref{cor:local-arbitrary}.
If no order bound is imposed, the minimal-subfamily assertion for
locally finite convex families is equivalent to $\mathrm{AC}_{\mathrm{fin}}$
by Theorem~\ref{thm:ball-unbounded}. The equal-radius examples give
necessity even for open covers of the entire tree.

\section{The diameter threshold for ball families}

The sufficient conditions in the preceding real-tree covering theorems
do not require an upper bound on tree diameter.
When all ball radii are at least $r$ and the tree has diameter
at most $2r$, every family of open or closed balls with a fixed finite
order bound has an inclusion-minimal subfamily with the same
union, even if the tree is incomplete.

\subsection{Centers and finite cores}

Kirk proved that every nonempty complete
$\mathbb R$-tree is hyperconvex \cite[Theorem~3.2]{Kirk1998}.
Aksoy and Oikhberg proved an exact-center theorem for
complete metric trees \cite[Theorem~6.2, pp.~26--27]{AksoyOikhberg2010}.
Their direct proof uses a sequence of point pairs in a bounded subset,
with distances tending to its diameter.
For complete trees, the intersection assertion below follows in ZFC.
Lemma~\ref{lem:intersection-chordal} gives nonempty finite intersections.
They are closed and convex, hence gated, and form a downward-directed family.
A bounded member contains no geodesic ray, so the intersection theorem applies
\cite[Section~2, fact~(2), and Proposition~3.1, pp.~1048--1049]{EspinolaKirk2006}.
Their proof recursively chooses a decreasing sequence of gated sets.
We use the chain of projections from a fixed root to give a direct ZF
proof that also supplies a one-point extension when needed for an
incomplete tree.

We first establish a common intersection property in ZF. Let $T$ be
any real tree and $\mathcal C$ a pairwise-intersecting family of
nonempty closed convex subsets, at least one of which is bounded.
There is an isometric real-tree extension $T^+$ obtained by adjoining at most one
point, and the closures of all members of $\mathcal C$ in $T^+$ have
a common point $q$. If $T$ is complete, no extension is needed.

Fix a root $o\in T$ and let $p_C$ be the projection of $o$ onto $C$,
with $h_C=d(o,p_C)$. By the projection property preceding
Lemma~\ref{lem:gate}, $p_C$ is the first point of $C$ on $[o,z]$ for
every $z\in C$.
For $C,D\in\mathcal C$ take $z\in C\cap D$.
Both $p_C$ and $p_D$ lie on $[o,z]$. If $h_C\leq h_D$, then
$p_D\in[p_C,z]\subseteq C$. Thus the projections form a chain in the
order from the root. Their depths are bounded above because each $C$
meets a fixed bounded member of $\mathcal C$. Put
$h=\sup_{C\in\mathcal C}h_C$. If $h=0$, every projection equals $o$,
so the assertion holds with $q=o$ and $T^+=T$. Suppose $h>0$. For each $0\leq t<h$, define $c_t$ to be the
point of $[o,p_C]$ at depth $t$ for any $C$ with $h_C>t$.
The chain property makes this point independent of the witness $C$,
and $t\mapsto c_t$ is an isometry of $[0,h)$ onto its image.
If $c_t$ has a limit in $T$ as $t$ approaches $h$, let $q$ be that limit
and put $T^+=T$. For a complete $T$, the limit exists by applying
completeness to $(c_{h(1-1/n)})_{n\geq2}$ and using the isometry of
the arc. If the arc has no limit in $T$, adjoin an endpoint $q$ to
$T$ at the end of this arc to obtain $T^+$, as in the description
of bounded open ends in \cite[longer version, pp.~6--7]{ChiswellMullerSchlagePuchta2008}.
In the latter case, put $s_x=d(o,x)$ for $x\in T$. The set of $t\in[0,h)$
with $c_t\in[o,x]$ is a nonempty initial interval, closed in
$[0,h)$ because $[o,x]$ is closed and $t\mapsto c_t$ is continuous.
Let $k_x$ be its supremum. If $k_x=h$, then $h\leq s_x$ and
$c_t$ tends to the point of $[o,x]$ at depth $h$, contrary to
the assumption that the arc has no limit in $T$.
Thus $k_x<h$ and $b_x=c_{k_x}$ is the last point of the common
initial arc. Extend $d$ by
$d(q,x)=d(x,q)=h+s_x-2k_x$ and $d(q,q)=0$.
Since $k_x<h$ and $k_x\leq s_x$, this distance is positive for
$x\in T$. It is the limit of $d(c_t,x)$ as $t\uparrow h$,
so the triangle inequality follows from that in $T$.
For $k_x\leq t<h$ and $z\in[b_x,x]$, the root paths give
$d(c_t,z)=t-k_x+d(b_x,z)$. Taking $t\uparrow h$ gives
$d(q,z)=h-k_x+d(b_x,z)$. Adjoin $q$ as the endpoint of the arc
$t\mapsto c_t$ for $k_x\leq t<h$. The extended arc and $[b_x,x]$ together form an isometric segment from $q$
to $x$. The original segments remain unchanged, and taking limits extends
the four-point inequality to the new endpoint. Hence $T^+$ is a real tree by
the characterization of real trees as geodesic spaces satisfying the
four-point inequality \cite[Definition~2.2 and the following remark, p.~1434]{Guirardel2004}.

For any $C\in\mathcal C$ with $h_C<h$, every $c_t$ with $h_C<t<h$
lies between $p_C$ and a projection of greater depth, both belonging
to $C$. Hence $q\in\overline C^{T^+}$. If $h_C=h$, then the endpoint
is $p_C$ itself and belongs to $C$. This proves the intersection
property, including the case in which the supremum is attained.

Suppose $T$ is isometrically embedded in a real tree $T^+$, and
$q\in\overline T^{T^+}$ satisfies $d(q,x)\leq r$ for every $x\in T$, with $r>0$.
Every open or closed ball $U$ of radius at least $r$ centered at $c\in T$
has $q$ in its closure in $T^+$. If $c=q$, then $q\in U$. Otherwise,
the segment observation before Lemma~\ref{lem:gate} applied to $T$
in $T^+$ gives $(q,c]\subseteq T$. Each $y\in(q,c]$ satisfies
$d(c,y)=d(c,q)-d(q,y)<r$. Hence $(q,c]\subseteq U$ and
$q\in\overline U^{T^+}$.

\begin{theorem}\label{thm:tree-balls-diameter-two}
In ZF, let $T$ be a complete metric $\mathbb R$-tree of diameter at
most $2r$, where $r>0$. Every locally finite family of subsets of $T$,
each representable as an open or closed ball of radius at least $r$, is finite.
Consequently, every locally finite cover by such balls has a
minimal subcover.
\end{theorem}

\begin{proof}
Let $\mathcal U$ be a locally finite family of open or closed balls
of radii at least $r$.
If $\mathcal U=\varnothing$, there is nothing to prove.
The closed $r$-balls centered at all points of $T$ are convex.
Any two meet at the midpoint of their centers. The intersection
property gives a point $q\in T$ with $d(q,c)\leq r$ for every $c\in T$.
The preceding ball-closure argument with $T^+=T$ puts $q$ in the
closure of every member.
Every neighborhood of $q$ meets every member of $\mathcal U$.
Local finiteness at $q$ makes $\mathcal U$ finite. A finite
cover has a minimal subcover by finite deletion.
\end{proof}

Aksoy, Borman and Westfahl proved that an open ball containing two
points also contains the closed ball centered at their midpoint
with radius half their distance
\cite[Theorem~1.13, p.~5, in arXiv version~2]{AksoyBormanWestfahl2008}.
We use the four-point inequality to treat both open and closed outer
balls in one argument.
When $T$ is isometrically
embedded in a real tree $T^+$, we view $T$ as a subspace of $T^+$
and use $d$ for the metric on $T^+$ and for its restriction to $T$.

\begin{lemma}\label{lem:tangent-containment}
Let $T$ be a metric $\mathbb R$-tree isometrically embedded in a
metric $\mathbb R$-tree $T^+$. Suppose that $q\in T^+$ and $r>0$
satisfy $d(q,x)\leq r$ for every $x\in T$. If $a,c\in T$,
$R\geq r$ and $d(q,c)=r$, then
\[
\begin{aligned}
 d(a,c)<R &\quad\Longrightarrow\quad B_T(c,r)\subseteq B_T(a,R),\\
 d(a,c)\leq R &\quad\Longrightarrow\quad B_T(c,r)\subseteq\overline B_T(a,R).
\end{aligned}
\]
In particular, if $d(q,a)=d(q,c)=r$ and $d(a,c)<r$, then
$B_T(a,r)=B_T(c,r)$.
\end{lemma}

\begin{proof}
Fix $z\in B_T(c,r)$. The four-point inequality in $T^+$
\cite[Definition~2.2 and the following remark, p.~1434]{Guirardel2004} gives
\[
 d(a,z)+r\leq\max\{d(a,q)+d(c,z),\,d(a,c)+d(q,z)\}.
\]
The first term is less than $2r\leq R+r$. The second is at most
$R+r$ if $d(a,c)\leq R$, and less than $R+r$ if $d(a,c)<R$.
Applying the inclusion in both
directions with $R=r$ gives equality in the stated case.
\end{proof}

\begin{theorem}\label{thm:diam2-thinning}
Fix $r>0$. Let $T$ be a metric $\mathbb R$-tree, let $T^+$ be an isometric
metric $\mathbb R$-tree extension of $T$, and suppose
$q\in T^+$ satisfies $d(q,x)\leq r$ for
every $x\in T$. Let $\mathcal U$ be a family of distinct open or
closed balls in $T$ with radii at least $r$. Let $\mathcal F$ consist
of the members with a closed-ball representation of radius at least
$r$ or an open-ball representation $B_T(c,R)$ with $R\geq r$ and
$R>d(q,c)$.
Put $X_0=(\bigcup\mathcal U)\setminus(\bigcup(\mathcal U\setminus\mathcal F))$.
Suppose that $\mathcal F$ is well-orderable and each point of $X_0$
belongs to finitely many members of $\mathcal F$. Then $\mathcal U$
has an inclusion-minimal subfamily with the same union.
\end{theorem}

\begin{proof}
Let $\mathcal H=\mathcal U\setminus\mathcal F$.
Fix $H\in\mathcal H$. Any ball representation of $H$ with
radius $R\geq r$ must be open. Since $H\notin\mathcal F$,
the center $c$ of that representation satisfies $R\leq d(q,c)$.
Together with $d(q,c)\leq r\leq R$, this gives $R=d(q,c)=r$.
We call these members tangent balls relative to $q$.
Lemma~\ref{lem:tangent-containment} allows the point $q$
to lie outside $T$. If two distinct tangent balls are represented
with radius $r$, neither contains the center of the other's representation.

For a tangent ball written as $H=B_T(c,r)$, a subfamily
$\mathcal A\subseteq\mathcal U$ covers $H$ exactly when
$c\in\bigcup\mathcal A$, by Lemma~\ref{lem:tangent-containment}.
We use the tangent balls themselves as labels, so no simultaneous choice of
their centers is needed. The restoration step follows the pattern of \cite[proof of Proposition~3.4(2), p.~5 of the arXiv version]{BanakhVanDerZypen2019}.

By definition $X_0\subseteq\bigcup\mathcal F$. Well-order
$\mathcal F$ and use its ordinal indices as distinct colors.
Each point of $X_0$ belongs to finitely many members of $\mathcal F$,
so Lemma~\ref{lem:color-deletion} with target $X_0$ gives a subfamily $\mathcal S\subseteq\mathcal F$
minimal among those covering $X_0$. Set
\[
 \mathcal V=\mathcal S\cup
   \{H\in\mathcal H:H\not\subseteq\bigcup\mathcal S\}.
\]
The family $\mathcal V$ has the same union as $\mathcal U$.
Every member of $\mathcal S$ has a private point in $X_0$,
which no tangent member contains. For a selected
$H=B_T(c,r)$, Lemma~\ref{lem:tangent-containment} implies
$c\notin\bigcup\mathcal S$. It also implies that
$c$ cannot belong to any different tangent member,
since the two balls would then coincide.
Thus $c$ is private to $H$. Every member of $\mathcal V$ has a
private point, so $\mathcal V$ is inclusion-minimal.
\end{proof}

\begin{theorem}\label{thm:tree-balls-central-finite-core}
In ZF, let $T$ be a metric $\mathbb R$-tree and let $r>0$.
Let $\mathcal U$ be a family of distinct subsets of $T$, each
representable as an open or closed ball of radius at least $r$.
If a point $q\in T$ satisfies $d(q,z)\leq r$ for all $z\in T$
and belongs to only finitely many members of $\mathcal U$, then
$\mathcal U$ has a subfamily $\mathcal V$
such that
\[
   \bigcup\mathcal V=\bigcup\mathcal U
\]
and no proper subfamily of $\mathcal V$ has the same union.
Consequently, every point-finite family of such balls has a minimal
subfamily with the same union if either
$T$ is complete with $\operatorname{diam}(T)\leq2r$ or the diameter
of $T$ is attained and is at most $2r$. If
$\operatorname{diam}(T)<2r$, every point-finite family of such balls
is finite even if $T$ is not complete.
\end{theorem}

\begin{proof}
All the assertions hold for the empty family, so assume that
$\mathcal U$ is nonempty. In particular, $T$ is nonempty.
For the first assertion, fix $q$ as in its hypotheses. Each closed
ball contains $q$, and an open ball contains $q$ exactly when the
distance from its center to $q$ is strictly less than its radius.
Hence $\mathcal F$ in the preceding theorem consists precisely of the
finitely many members containing $q$, so that theorem applies.

For the remaining assertions, suppose that $\mathcal U$ is
point-finite. If $T$ is complete and has diameter at most $2r$,
the closed-ball argument in the proof of
Theorem~\ref{thm:tree-balls-diameter-two}, which depends only on $T$
and $r$, gives a point $q\in T$ with $d(q,z)\leq r$ for all $z\in T$.
Point-finiteness supplies the finite core at $q$.

When completeness is not assumed, we use the midpoint estimate underlying
\cite[Lemma~3.6, p.~10, in arXiv version~2]{AksoyBormanWestfahl2008}.
Take $a,b\in T$ at distance
$\ell$ and let $m$ be the midpoint of $[a,b]$.
The tripod property gives, for every $z\in T$,
\[
 d(m,z)=\max\{d(a,z),d(b,z)\}-\frac{\ell}{2}
 \leq D-\frac{\ell}{2},\qquad D=\operatorname{diam}(T).
\]
If the diameter $D\leq2r$ is attained, take $\ell=D$.
Then $d(m,z)\leq D/2\leq r$ and the finite core condition
follows from point-finiteness, giving a minimal subfamily.
If $D<2r$ and $D>0$, choose $a,b$ with
$\ell>2(D-r)$, as is possible from the definition of diameter.
The displayed estimate gives $d(m,z)<r$ for every $z$.
Every ball of radius at least $r$ therefore contains $m$,
and point-finiteness makes the family finite. If $D=0$,
the same conclusion follows because $T$ has at most one point.
\end{proof}

The requirement in Theorem~\ref{thm:tree-balls-central-finite-core} that $q$
belong to only finitely many members of $\mathcal U$ is weaker than
point-finiteness. Take a star with arms of length $r/2$, with tips $q$
and $c_n$ for $n\geq1$. Every point is within $r$ of $q$. Among the open
balls of radius $r$ centered at the tips, only the ball at $q$ contains
$q$, while all the balls contain the junction. The balls cover the star,
and each tip is private to its own ball.

Whenever $q\in T$ is within $r$ of every point of $T$, any point-finite
family consisting entirely of closed balls of radii at least $r$ is
finite, since all members contain $q$.

The midpoint argument also gives finiteness of locally
finite families without assuming completeness. On a nonempty tree
of diameter less than $2r$, there is a point common to all balls
of radii at least $r$, as shown above.
If the diameter is attained and is at most $2r$, the midpoint of
a diameter-realizing pair lies in the closure of every such ball. Thus every locally
finite family of these balls is finite in either case. On an empty tree
there are no balls with centers in the tree.

The finiteness conclusion of Theorem~\ref{thm:tree-balls-diameter-two}
fails if local finiteness is weakened to point-finiteness,
even for covers of order two. Consider a metric
star with infinitely many segments of length $r$, all meeting at
a center $o$. The open ball $B(o,r)$ and the open balls of radius
$r$ centered at the tips form an infinite point-finite cover of
order at most two. Every neighborhood of $o$ meets infinitely many
of the tip-centered balls.

\subsection{Virtual centers and finite-order ball families}
\label{sec:diam2-incomplete}

An incomplete real tree of diameter $2r$ need not contain a point
within distance $r$ of every point of the tree.

Aksoy, Borman and Westfahl proved that if a subset of a real tree
has diameter $2r$, then for every $\varepsilon>0$ it lies in an open
ball of radius $r+\varepsilon$ in that tree
\cite[Lemma~3.6, p.~10, in arXiv version~2]{AksoyBormanWestfahl2008}.
We show that the exact bound $r$ is attained after adjoining at most one
point.

\begin{theorem}\label{thm:diam2-virtual-center}
In ZF, fix $r>0$. For every nonempty metric $\mathbb R$-tree $T$ of diameter
at most $2r$, there is an isometric real-tree extension $T^+$
obtained by adjoining at most one point, together with a point
$q\in\overline{T}^{T^+}$ satisfying $d(q,x)\leq r$ for all $x\in T$.
\end{theorem}

\begin{proof}
Apply the intersection property above to the family of all closed
$r$-balls centered in $T$. They are bounded and convex, and any two
meet at the midpoint of their centers. The point $q$ of the resulting
extension belongs to the closure of each such ball, and continuity of
the distance function gives $d(q,x)\leq r$ for every $x\in T$.
In particular $q\in\overline T^{T^+}$.
\end{proof}

If $\operatorname{diam}(T)=2r$, such a center satisfies
\[
 \sup_{y\in T}d(x,y)=r+d(x,q)\qquad(x\in T^+).
\]
For the corresponding formula on finite weighted tree networks, see
\cite[Lemma~1, pp.~17--18]{BoseDeCarufelGrimmMaheshwariSmid2015}.
The upper bound follows from the triangle inequality. For $a,b\in T$
at distance $\ell$, their midpoint $m$ satisfies $d(q,m)\leq r-\ell/2$
by the midpoint formula. The same formula gives
$\max\{d(x,a),d(x,b)\}=d(x,m)+\ell/2\geq d(x,q)-r+\ell$.
Taking the supremum over all such pairs proves equality without
selecting a sequence of pairs. In particular, $q$ is the unique point
of $T^+$ within distance $r$ of every point of $T$.

If $\operatorname{diam}(T)=2r$ and $q\notin T$, then $T^+$ is not locally
compact at $q$. Otherwise a sphere $S$ of sufficiently small radius
$s\in(0,r)$ about $q$ would be compact as a closed subset of a compact
neighborhood of $q$. For every $0<\eta<r-s$, take $a,b\in T$ with
$d(a,b)>2r-\eta$. Both $d(q,a)$ and $d(q,b)$ exceed $r-\eta$, and the
common initial segment of $[q,a]$ and $[q,b]$ has length less than
$\eta/2$. For $\eta<2s$, their points at distance $s$ from $q$ are
therefore at distance greater than $2s-\eta$. It follows that
$\operatorname{diam}(S)=2s$. The distance attains its maximum on the
compact product $S\times S$. Since $T^+=T\cup\{q\}$, the two points
attaining it lie in $T$. Their segment passes through $q$,
contradicting the convexity of $T$ in $T^+$.

We use the following observation to obtain a sequence eventually lying
in each member when a common point of their closures is missing from the
tree.
Suppose $T$ is isometrically embedded in a real tree $T^+$, so that
$T$ is convex there, and $q\in T^+$
belongs to the closure in $T^+$ of each member of a nonempty family
$\mathcal U$ of convex subsets of $T$. For $x\in U$ and $U\in\mathcal U$,
the segment observation preceding Lemma~\ref{lem:gate}, applied in $T^+$,
gives $(q,x]\subseteq U$.
If $q\notin T$, fix $o\in T$. Applying the same argument to $T$
shows that $(q,o]\subseteq T$. For each $n\geq1$, let
$x_n\in[q,o]$ be the point with $d(q,x_n)=d(q,o)/n$. These points
belong to $T$. Fix $U\in\mathcal U$ and take $x\in U$. The arcs
$[q,o]$ and $[q,x]$ share an initial segment of positive length,
since otherwise $q\in[o,x]\subseteq T$. As $(q,x]\subseteq U$, there
is an integer $N\geq1$ such that $x_n\in U$ whenever $n\geq N$.
Thus, when $q\notin T$, every member contains a tail of the sequence
and $\mathcal U$ has the finite-intersection property.

Under the common-closure hypothesis, a point-finite family $\mathcal U$
is locally finite at every $x\in T\setminus\{q\}$. In fact, put $z$
at the midpoint of $[q,x]$. Since $q\in\overline T^{T^+}$, we have
$z\in T$. If $d(x,y)<d(q,x)/2$, the arc $[q,y]$ contains $z$.
Hence every member meeting the open ball about $x$ of radius
$d(q,x)/2$ contains $z$, by the convexity observation above.
Since only finitely many members of $\mathcal U$ contain $z$, the family is
locally finite at $x$.

\begin{theorem}\label{thm:diam2-finite-order}
In ZF, fix $r>0$ and a positive integer $k$.
Every family of distinct open or closed balls of radii at
least $r$ in a metric $\mathbb R$-tree of diameter
at most $2r$ has an inclusion-minimal subfamily
with the same union if the family has cover order at most $k$.
Neither completeness nor local compactness is needed.
\end{theorem}

\begin{proof}
We may assume the tree and family are nonempty.
Obtain $T^+$ and $q$ from Theorem~\ref{thm:diam2-virtual-center}
and consider first the case $q\in T$. The finite-order bound makes the
family of balls containing $q$ finite, so
Theorem~\ref{thm:tree-balls-central-finite-core} applies.
If $q\notin T$, the ball-closure argument preceding
Theorem~\ref{thm:tree-balls-diameter-two} puts $q$ in the closure of
every ball in $T^+$. The common
closure-point observation shows that the ball family has the
finite-intersection property. The order bound therefore makes the
entire family finite, of size at most $k$, and finite deletion gives
the assertion.
\end{proof}

In particular, if the finite-order family is locally finite in $T$,
it is finite in either case. When $q\in T$, every ball has $q$ in its
closure, so local finiteness at $q$ suffices. When $q\notin T$, the
order bound already gives finiteness.

On a locally compact real tree of diameter at most $2r$, every
point-finite family of open or closed balls of radii at least $r$
is locally finite. The conclusion for a missing center follows from
the common closure-point observation.
If $q$ belongs to the tree, choose $0<s<r$ such that
$\overline B_T(q,s)$ is compact, and cover this compact ball by finitely
many open $s$-balls centered at points of a finite set $P$ in it.
Any open ball $B_T(c,r)$ with $d(q,c)=r$ meets $P$. If $z$ is
the point of $[q,c]$ at distance $s$ from $q$, then some $p\in P$
satisfies $d(p,z)<s$, so $d(p,c)<r$. Every other member contains $q$.
Thus every member meets the finite set $P\cup\{q\}$, and the family
is finite by point-finiteness.
The infinite star at the end of the preceding subsection shows that
local compactness cannot be omitted for families of open balls.

For families of closed balls under these diameter and radius bounds,
point-finiteness implies local finiteness without any assumption of local
compactness. A center $q$ in the tree belongs to every
member, and a missing center gives local finiteness by the common
closure-point observation. Any such family of closed balls has
the finite-intersection property, since two balls meet at the midpoint
of their centers and the finite Helly property applies. Thus a family
of closed balls of order at most $k$ has at most $k$ members.

\subsection{Countable choice for finite sets and classification by diameter and order}

We turn to the exact point-finite threshold of
Theorem~\ref{thm:diam2-exact-cacfin}. Recall that the
eccentricity of $x$ in a metric tree $T$ is
$\sup_{y\in T}d(x,y)$.

\begin{proof}[Proof of Theorem~\ref{thm:diam2-exact-cacfin}]
Assume $\mathrm{CAC}_{\mathrm{fin}}$ and let $\mathcal U$
be as in assertion~\ref{itm:diam2-pointfinite} of
Theorem~\ref{thm:diam2-exact-cacfin}.
If $\mathcal U$ is empty, the assertion holds. Otherwise,
its members are nonempty and hence $T$ is nonempty.
Take the extension $T^+$ and the virtual center $q$ from
Theorem~\ref{thm:diam2-virtual-center}. If $q\in T$, Theorem~\ref{thm:tree-balls-central-finite-core} gives
the conclusion in ZF. Suppose $q\notin T$. All the balls have $q$ in
their closure in $T^+$. By the common closure-point observation, there is a sequence $(x_n)_{n\geq1}$ in $T$ such that each ball contains
$x_n$ for all sufficiently large $n$. Thus
\[
 \mathcal U=\bigcup_{n\geq1}\{U\in\mathcal U:x_n\in U\}.
\]
Each family in this union is finite by point-finiteness. Under
$\mathrm{CAC}_{\mathrm{fin}}$, a countable union of finite sets is
countable \cite[Definition~8(12), (18) and Remark~2(i), pp.~71--72]{KeremedisTachtsisWajch2021}.
For the direction needed here, apply $\mathrm{CAC}_{\mathrm{fin}}$ to
the finite nonempty sets of linear orders of the families in this union.
Assign to each member the least index at which it occurs and its rank
in the corresponding order. This gives an injection into
$\omega\times\omega$, without choosing any points from the balls.
Lemma~\ref{lem:color-deletion}, with distinct ordinal colors, gives
assertion~\ref{itm:diam2-pointfinite}.

Since every locally finite cover is point-finite, this implies
assertion~\ref{itm:diam2-local} in both the open and the closed case.
The finite-intersection property follows from the eccentricity bound.
The centers of any two radius-$r$ balls are at distance less than
$2r$, so the balls meet at their midpoint. Lemma~\ref{lem:intersection-chordal}
then gives the finite-intersection property.

For the converse, assume assertion~\ref{itm:diam2-local}
and prove $\mathrm{CAC}_{\mathrm{fin}}$.
Let $(A_n)_{n\geq1}$ be a sequence of nonempty finite
sets. We construct a tree and a ball cover for which every minimal
subcover determines exactly one label from each $A_n$.
The construction does not select an element from any of
the sets $A_n$ in advance.

First take $r=1$. For a related tree with unit segments attached at the
points $1/n$ of a backbone $[0,1]$, see
\cite[Example~2.2, p.~6, in arXiv version~2]{AksoyBormanWestfahl2008}.
The tree obtained by removing its backbone endpoint $0$ appears in
\cite[Remark~2.4, p.~7 of arXiv version~2]{AthreyaLoehrWinter2016}.
Set
\[
 e_n=\frac1{100(n+1)},\qquad
 b_n=\frac12-4e_n,\qquad
 h_n=\frac12-\frac52e_n.
\]
We construct a tree $\widehat T$ starting with a backbone
$[0,3/4]$ whose endpoint $q$ has height zero. Write $o$ for its tip
of height $3/4$ and $x_n$ for the point of height $e_n$.
At $x_n$ attach a common stem ending at a vertex
$B_n$ of height $b_n$, and continue along a witness
segment to a tip $p_n$ of height $1-5e_n$.
For each $a\in A_n$ attach a separate arm at $B_n$.
Place a fork $J_{n,a}$ at height $h_n$ and continue
to a tip $w_{n,a}$ of height $1-7e_n/2$.
From $J_{n,a}$ attach a side arm, with a marked
point $g_{n,a}$ at height $1-2e_n$ and a tip
$z_{n,a}$ at height $1-e_n/2$.
The arms intersect only at the specified junctions.
Equip $\widehat T$ with its path metric $d$. Every height is
measured from $q$ in $\widehat T$.
Figure~\ref{fig:exact-two-tree} shows the backbone and the segments
for one index and one label.

\begin{figure}[htbp]
\centering
\begin{tikzpicture}[x=1.0cm,y=0.72cm,every node/.style={inner sep=2pt}]
  \coordinate (q) at (0,-1.15);
  \coordinate (x) at (0,0);
  \coordinate (o) at (0,1.25);
  \coordinate (B) at (1.75,0);
  \coordinate (p) at (3.1,1.25);
  \coordinate (J) at (3.65,0);
  \coordinate (w) at (7.05,0);
  \coordinate (g) at (5.25,-1.15);
  \coordinate (z) at (7.05,-1.15);
  \draw (q)--(o) (x)--(B)--(J)--(w) (B)--(p) (J)--(g)--(z);
  \foreach \vertex in {x,o,B,p,J,w,g,z} \fill (\vertex) circle (1.25pt);
  \draw[fill=white] (q) circle (2pt);
  \node[left] at (q) {$q$};
  \node[left] at (x) {$x_n$};
  \node[left] at (o) {$o$};
  \node[above left] at (B) {$B_n$};
  \node[above] at (p) {$p_n$};
  \node[above] at (J) {$J_{n,a}$};
  \node[above] at (w) {$w_{n,a}$};
  \node[below] at (g) {$g_{n,a}$};
  \node[below] at (z) {$z_{n,a}$};
\end{tikzpicture}
\caption{Segments of the exact-$2r$ construction after scaling to $r=1$. The open marker denotes the endpoint $q$ removed from $\widehat T$. Other indices and labels are omitted. The drawing is schematic.}
\label{fig:exact-two-tree}
\end{figure}
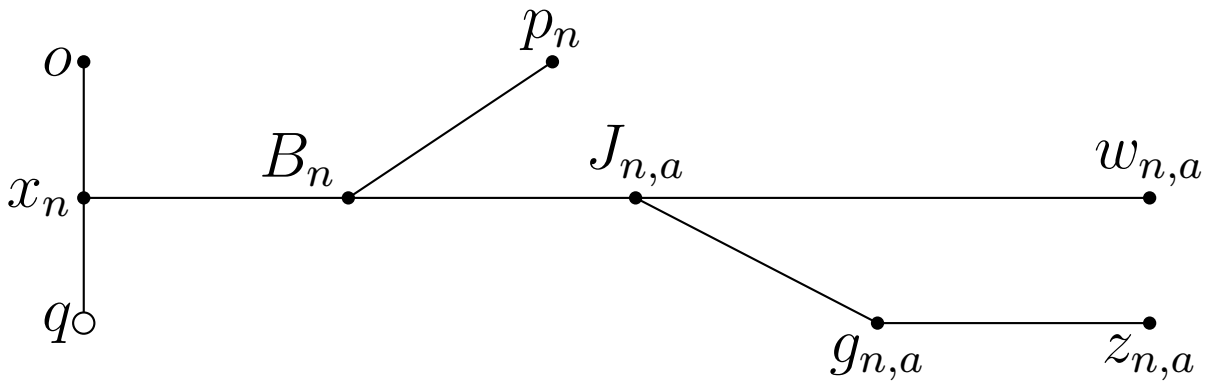

Set $T=\widehat T\setminus\{q\}$ with the restricted metric,
also denoted by $d$. Since $q$ is an endpoint of $\widehat T$,
the segment between any two points of $T$ remains in $T$.
Thus $T$ is a real tree. Let
\[
 H=B_T(o,1),\qquad
 W_{n,a}=B_T(w_{n,a},1),\qquad
 G_{n,a}=B_T(g_{n,a},1).
\]
Set
\[
 \mathcal U=\{H\}\cup
 \{W_{n,a},G_{n,a}:n\geq1,\ a\in A_n\}.
\]
The distance calculations below show that $o$ is private to $H$ and
$z_{n,a}$ is private to $G_{n,a}$. They also show that every subcover must
contain at least one $W_{n,a}$ with $a\in A_n$ to cover $p_n$.
Distances along the shared root paths give the following
values in the $n$-th attached subtree, where $e=e_n$.
Formulas involving both $a$ and $b$ refer to distinct labels, $a\ne b$.
\[
\begin{aligned}
 d(w_{n,a},p_n)&=1-e/2,
 &d(g_{n,a},p_n)&=1+e,\\
 d(g_{n,a},z_{n,a})&=3e/2,
 &d(w_{n,a},z_{n,a})&=1+e,\\
 d(w_{n,b},z_{n,a})&=1+4e,
 &d(g_{n,b},z_{n,a})&=1+11e/2,\\
 d(w_{n,b},w_{n,a})&=1+e,
 &d(g_{n,a},w_{n,a})&=1-e/2.
\end{aligned}
\]
In particular, $p_n$ belongs to every $W_{n,a}$
but to no $G_{n,a}$, and $z_{n,a}$ belongs to
$G_{n,a}$ but to no other ball associated with
the $n$-th attached subtree. The centers $w_{n,a}$ distinguish
the balls $W_{n,a}$ for different labels $a$.
Balls centered in other attached subtrees do not contain
these witnesses. Since $e_j\leq1/200$ for every index and the paths from $q$ to
distinct attached subtrees share an initial segment of height
at most $\min(e_n,e_m)$, each center-to-witness distance is at least
$2-11/200>1$.
The distances from the backbone tip also satisfy
\[
\begin{aligned}
 d(o,w_{n,a})&=7/4-11e_n/2>1,
 &d(o,g_{n,a})&=7/4-4e_n>1,\\
 d(o,p_n)&=7/4-7e_n>1,
 &d(o,z_{n,a})&=7/4-5e_n/2>1.
\end{aligned}
\]
Thus $o$ belongs only to $H$. The only balls
containing $p_n$ are $W_{n,a}$ with $a\in A_n$,
and $z_{n,a}$ belongs only to $G_{n,a}$. These points,
together with the centers $w_{n,a}$, show that all the balls
are pairwise distinct.

We verify that $\mathcal U$ covers the entire tree $T$,
not merely its marked vertices. The ball $H$ covers the remaining
backbone $(q,o]$, since $d(o,x)<3/4$ for $x\in(q,o]$.
Every $G_{n,a}$ covers the
common stem and both arms bearing
the label $a$. The distances from its center to
$x_n$, $B_n$, $w_{n,a}$ and $z_{n,a}$ are respectively
\[
 1-3e_n,\qquad \frac12+2e_n,\qquad
 1-e_n/2,\qquad 3e_n/2,
\]
all strictly less than one. Every $W_{n,a}$ covers
the witness segment $[B_n,p_n]$, since its distances
to the endpoints are $1/2+e_n/2$ and $1-e_n/2$.
For each of the attached segments, both endpoints lie in one
of these balls. Convexity then places the whole
segment in that ball. Since every $A_n$ is nonempty,
the displayed family covers the tree.

A subcover must contain $H$ and all $G_{n,a}$,
by the private points $o$ and $z_{n,a}$. It must
also contain at least one $W_{n,a}$ for each $n$,
by $p_n$. In any subcover the retained $W$-balls cover every
witness segment, and the compulsory balls cover the rest of the tree.
If two distinct balls $W_{n,a}$ and $W_{n,b}$ are retained for the same
$n$, either can be deleted because the other still covers the witness
segment $[B_n,p_n]$. Conversely,
given a choice function $f$ for $(A_n)$, retain $W_{n,f(n)}$
for each $n$, along with $H$ and every $G_{n,a}$. This is a
minimal subcover. The points $o$ and $z_{n,a}$ remain private,
and each $p_n$ is private to the retained $W_{n,f(n)}$.
Consequently,
\[
 \mathcal U\text{ has a minimal subcover}
 \quad\Longleftrightarrow\quad
 \prod_{n\geq1}A_n\ne\varnothing.
\]

Every point $x$ of $T$ has depth $u=d(q,x)$ strictly
between zero and one. In particular, the centers of the displayed balls
lie at distance strictly less than one from $q$. For $n<m$ and arbitrary
$a\in A_n$, $b\in A_m$,
\[
 d(z_{n,a},z_{m,b})
 =2-\frac{e_n+e_m}{2}-2e_m.
\]
The depth bound gives $\operatorname{diam}(T)\leq2$ by the triangle
inequality. Since $e_n\to0$ and each $A_n$ is nonempty, the displayed
distances give equality without choosing a sequence of labels.
The backbone points $x_n$ converge to $q$ in $\widehat T$, so $T$ is
incomplete. The eccentricity formula in Section~\ref{sec:diam2-incomplete}
gives
\[
 \sup_{y\in T}d(x,y)=1+u<2\qquad(x\in T).
\]
Thus $q$ is the only point of $\widehat T$ at distance at most one
from every point of $T$.

We verify local compactness and $\sigma$-compactness
directly in ZF\@. Let $P_n$ be the finite
subtree attached at $x_n$, including $x_n$. Every
$P_n$ is a finite union of compact segments because
$A_n$ is finite. Hence
\[
 K_N=[x_N,o]\cup\bigcup_{n=1}^{N}P_n
 \qquad(N\geq1)
\]
is compact. The $K_N$ are increasing and exhaust
$T$. To check local compactness, fix $x\in T$ of depth $u>0$.
Take $N$ such that $x\in K_N$ and $e_N<u/12$. For every
$y\in T\setminus K_N$, the segment $[x,y]$ passes through
$x_N$, so $d(x,y)\geq d(x,x_N)=u-e_N>u/4$. Hence the closed
ball $\overline B_T(x,u/4)$ is a closed subset of the compact
set $K_N$ and is compact.

Since $x\in K_N$, the segments from $x$ to $w_{n,a}$ and $g_{n,a}$
pass through $x_n$ whenever $n>N$ and $a\in A_n$. As $e_n<u/12$,
\[
 d(x,w_{n,a})=1+u-11e_n/2>1+u/2,
 \qquad
 d(x,g_{n,a})=1+u-4e_n>1+u/2.
\]
Therefore $B_T(x,u/4)$ meets no $W_{n,a}$ or
$G_{n,a}$ with $n>N$. There are only finitely many balls from
the first $N$ attached subtrees, so $\mathcal U$ is locally finite.

The preceding eccentricity bound gives the finite-intersection
property for $\mathcal U$, as in the sufficient direction.

We show that every Cauchy filter in $\widehat T$ converges. For each $z\in T$, the
closed ball $K_z=\overline B_{\widehat T}(z,d(q,z)/4)$
is compact by the preceding argument, since it misses
$q$ and equals its counterpart in $T$.
Let $\mathcal F$ be a Cauchy filter on $\widehat T$.
If $q$ is a cluster point, then $\mathcal F$ converges
to $q$. Otherwise, for some $\delta>0$ there is
$F_0\in\mathcal F$ disjoint from $B(q,\delta)$.
Choose $F_1\in\mathcal F$ of diameter less than
$\delta/4$ and one $z_0\in F_0\cap F_1$. Then
$d(q,z_0)\geq\delta$ and $F_0\cap F_1\subseteq K_{z_0}$.
By upward closure, $K_{z_0}\in\mathcal F$.
The family $\{\overline{K_{z_0}\cap F}^{\,K_{z_0}}:F\in\mathcal F\}$
has the finite-intersection property.
Compactness gives a cluster point of $\mathcal F$ in $K_{z_0}$,
and the Cauchy property ensures convergence to that point.
Thus $\widehat T$ is a completion of $T$. Its failure of local
compactness at $q$ follows from the diameter-$2r$ argument in
Section~\ref{sec:diam2-incomplete}.
The deletion of the endpoint is essential to point-finiteness of this
infinite cover. Since every ball center has depth strictly less than one,
the balls with the same centers and radii in $\widehat T$ all contain $q$.
Rescaling the metric by $r$ supplies the asserted
tree and radius-$r$ cover. By assertion~\ref{itm:diam2-local}, it has a minimal
subcover, which determines a unique label from each $A_n$.
For the closed version, replace each open ball by the corresponding closed
ball. The distance inequalities used to determine membership of the markers
and to cover the segments are strict. The strict neighborhood estimates for
local finiteness also remain valid. Thus the closed cover has the same criterion for
minimal subcovers and gives the same choice function.
The same strict estimates give a mixed cover with $H$ closed and
the $W_{n,a}$ and $G_{n,a}$ open.
This proves $\mathrm{CAC}_{\mathrm{fin}}$.
\end{proof}

The arc interiors $(J_{n,a},z_{n,a})$ are pairwise disjoint and open in $T$.
Given a well-orderable network, fix a well-order of it. To each label pair
$(n,a)$ assign the least index of a nonempty network member contained in the
corresponding arc interior. The indices are distinct. Sending $(n,a)$ to the
pair consisting of $n$ and the rank of its index among the indices for
labels in $A_n$ gives an injection into $\omega\times\omega$.
The least rank in each $A_n$ gives a choice function.
Conversely, if the label pairs form a countable set,
rational subdivisions of the backbone, stems and arms give a
countable dense set. Since separable metric spaces have well-orderable
bases in ZF, separability and the existence of a well-orderable network
are equivalent here to countability of the label pairs. In particular,
if $(A_n)$ has no choice function, $T$ has no well-orderable network.
Thus the assertion that every
locally compact, $\sigma$-compact real tree satisfies the network
hypothesis of Theorem~\ref{thm:wellordered-base} implies
$\mathrm{CAC}_{\mathrm{fin}}$.

If $\mathrm{CAC}_{\mathrm{fin}}$ fails, a minimal subcover can exist
in this construction without a well-orderable network on the tree.
To see this, take a sequence $(C_n)_{n\geq1}$
of nonempty finite sets without a choice function and put
$A_n=(C_n\times\{0\})\cup\{(0,1)\}$.
The sequence $(A_n)$ has a choice function given by its distinguished
element $(0,1)$. If the label pairs for $(A_n)$ formed a countable set,
then the label pairs for $(C_n\times\{0\})$ would be countable as well.
Taking the least index in an enumeration of those pairs for each $n$
would give a choice function for $(C_n)$. The resulting tree thus has
no well-orderable network, although the displayed ball cover has a
minimal subcover.

Although this cover is locally finite, it has no finite order bound.
If $m\leq n$ and $a\in A_m$,
then the backbone point $x_n$ belongs to both
$W_{m,a}$ and $G_{m,a}$, because
\[
 d(x_n,w_{m,a})=1-7e_m/2-e_n<1,
 \qquad
 d(x_n,g_{m,a})=1-2e_m-e_n<1.
\]
It also belongs to $H$. Thus the number of cover members containing $x_n$
is at least $1+2\sum_{m\leq n}|A_m|\geq1+2n$.

For a diameter bound above $2r$, a cover using both open and closed
balls can encode choice from nonempty sets of size at most the cover
order bound. Fix $r>0$, $\varepsilon>0$, and an integer
$m\geq2$. Scale to $r=1$
and take $0<\theta<\min\{1/100,\varepsilon/28\}$.
Given a nonempty family $(A_i)_{i\in I}$ of sets with $1\leq|A_i|\leq m$,
attach a fixed segment of length $1-\theta$ to a root $o$, ending at $h$.
For each $i$, attach a trunk of length $\theta$ from $o$ to $x_i$.
For each $a\in A_i$, attach at $x_i$ a separate segment of length
$1/2+\theta$ ending at a fork, then two branches ending at $w_{i,a}$
and $g_{i,a}$, both at distance one from $x_i$. Continue the latter
branch for $3\theta$ to a tip $z_{i,a}$. Use the open unit balls $H$
at $h$ and $G_{i,a}$ at $g_{i,a}$, and the closed unit balls $W_{i,a}$
at $w_{i,a}$.

The hub $H$ contains the fixed segment and covers each trunk except
$x_i$. Each $G_{i,a}$ covers its labeled branch apart from $x_i$.
$d(g_{i,a},x_i)=1$, $d(g_{i,a},w_{i,a})=1-2\theta$ and
$d(g_{i,a},z_{i,a})=3\theta$. It cannot meet the rest of the tree,
since every path from its center to the rest passes through $x_i$.
Each $W_{i,a}$ contains $x_i$ and, outside $x_i$, lies in its own
labeled branch. The root $o$ is private to $H$ because its distances
to $w_{i,a}$ and $g_{i,a}$ are $1+\theta$ for every $i,a$.
The tip $z_{i,a}$ is private to $G_{i,a}$ because $H$ and the balls
of the other labeled branches miss it and $d(w_{i,a},z_{i,a})=1+\theta$.
Each center $w_{i,a}$ distinguishes $W_{i,a}$ from the other
$W$-balls in its block, and $x_i$ belongs exactly to those balls.
Hence a subcover is minimal precisely
when it contains $H$, all the $G$-balls and exactly one $W$-ball from
each block. The order is at most $m$, since only the $W$-balls occur
at $x_i$ and every other point belongs to at most two members.
The cover is locally finite at the root because $B(o,\theta)$ meets
only $H$, and each other point has a neighborhood meeting at most
one finite block in addition to $H$. Each component of the tree minus
$o$, with $o$ adjoined, is a finite union of compact segments, so the filter
argument in Proposition~\ref{prop:near-two} gives completeness. The distance
from $h$ to any $z_{i,a}$ is $2+3\theta$, and the diameter is at most
$2+8\theta<2+\varepsilon$. A minimal subcover gives a choice
function for $(A_i)_{i\in I}$, establishing the lower bound
$\mathrm{AC}_{\leq m}$ even for these complete trees.

\begin{corollary}\label{cor:diameter-order-phase}
Fix $r>0$ and an integer $m\geq2$.
For $D\geq0$, consider the assertion that every locally finite
cover of a metric $\mathbb R$-tree of diameter at most $D$ by distinct
balls of radii at least $r$ has a minimal subcover. The exact strengths over ZF
are given in the table according to the cover order and types of balls.
The first result column applies separately to covers by open balls and covers
by closed balls. In the second column either type is allowed for each
member. The last column applies separately to all three classes.
\[
\begin{array}{c|cc|c}
 &\multicolumn{2}{c|}{\text{order at most }m}&\text{no order bound}\\
 &\text{one type}&\text{both types allowed}&\text{all three cases}\\
\hline
D<2r &\text{ZF}&\text{ZF}&\text{ZF}\\
D=2r &\text{ZF}&\text{ZF}&\mathrm{CAC}_{\mathrm{fin}}\\
D>2r
 &\mathrm{AC}_{\leq m-1}&\mathrm{AC}_{\leq m}&\mathrm{AC}_{\mathrm{fin}}.
\end{array}
\]
Here ``ZF'' means that the assertion is provable
without any additional choice axiom, and each other entry
means equivalence over ZF to the displayed principle.
The same classification holds when every ball is
required to have radius exactly $r$.
For $m=2$, the principle $\mathrm{AC}_{\leq m-1}$
is already provable in ZF\@. Covers of order at most
one are minimal without any restriction on diameter.
\end{corollary}

\begin{proof}
For $D<2r$, Theorem~\ref{thm:tree-balls-central-finite-core}
shows that every point-finite family of such balls is finite,
even without completeness. Hence a locally finite cover has
a minimal subcover in ZF, regardless of its order.

At $D=2r$, both finite-order entries follow from
Theorem~\ref{thm:diam2-finite-order}, which does
not even require local finiteness or a cover of the
entire tree. Without an order bound, assertion~\ref{itm:diam2-pointfinite}
of Theorem~\ref{thm:diam2-exact-cacfin} gives sufficiency of
$\mathrm{CAC}_{\mathrm{fin}}$. Assertion~\ref{itm:diam2-local} of
that theorem gives necessity, already for equal-radius covers.

For $D>2r$, set $\varepsilon=D/r-2>0$.
The finite-order upper bound for all-open and all-closed covers
follows from Proposition~\ref{prop:local-convex}. When both ball types
are allowed it follows from Theorem~\ref{thm:local-convex-mixed}. Without an order bound,
the upper bound for all three classes follows from assertion~(\ref{itm:ball-unbounded-local})
of Theorem~\ref{thm:ball-unbounded}.
The lower bounds follow from Proposition~\ref{prop:near-two} and the
mixed construction preceding the corollary. These witnesses and
those in Theorem~\ref{thm:diam2-exact-cacfin} use equal-radius balls.
\end{proof}

In the row $D>2r$, the two finite-order entries coincide when $m=4$,
since $\mathrm{AC}_{\leq3}$ and $\mathrm{AC}_{\leq4}$ are both equivalent
to $\mathrm{AC}_2\wedge\mathrm{AC}_3$ over ZF.

If only complete trees are considered, every
entry remains unchanged except the case $D=2r$ without an order bound,
which is provable in ZF by
Theorem~\ref{thm:tree-balls-diameter-two}.
At the diameter bound $D=2r$, the change from ZF to
$\mathrm{CAC}_{\mathrm{fin}}$ without an order bound therefore comes from
allowing incomplete trees in any of the three classes.

Now drop local finiteness and fix $m\in\{2,3,4\}$. Consider covers
of order at most $m$ of an entire real tree of diameter at most $D$
by balls of radii at least $r$. If $D\leq2r$, all three classes of
covers have minimal subcovers in ZF by
Theorem~\ref{thm:diam2-finite-order}. If $D>2r$, the exact choice
principle is $\mathrm{AC}_{\leq m-1}$ for open balls and
$\mathrm{AC}_{\leq m}$ for closed balls or when both types are allowed.
The equivalences hold even for complete trees and balls of radius
exactly $r$.

For open balls, the upper bounds at orders two and three follow from
Proposition~\ref{prop:order-two} and assertion~\ref{itm:connected-three}
of Theorem~\ref{thm:triple-main}. At order four use
Theorem~\ref{thm:fourfold-main}, since $\mathrm{AC}_{\leq3}$ is
equivalent over ZF to $\mathrm{AC}_2\wedge\mathrm{AC}_3$.
The lower bounds already hold for locally finite covers by
Proposition~\ref{prop:near-two}.

For all-closed covers and for the class allowing both ball types,
use the intersection graph from Lemma~\ref{lem:intersection-chordal}.
At order two it is a forest.
Each nonempty component has exactly two proper colorings by two
fixed colors, as follows by coloring by distance parity from any
one vertex. Use $\mathrm{AC}_2$ to choose a coloring on each component.
At orders three and four use Lemmas~\ref{lem:all-chordal}
and~\ref{lem:four-chordal}, respectively. At order four the upper bound
uses only $\mathrm{AC}_2\wedge\mathrm{AC}_3$, which is equivalent to
$\mathrm{AC}_{\leq4}$ over ZF\@.
In each case Lemma~\ref{lem:color-deletion} gives a minimal subcover.

For necessity, divide distances by the original radius $r$ and put
$L=D/r$. Start with the mixed unit-ball construction above.
Use an arbitrary nonempty family of nonempty sets $A_i$
of size at most $m$ and choose $\theta$ with
$0<\theta<\min\{1/100,(L-2)/8\}$.
Change the length of the fixed segment to $1-\theta/2$ and
move $g_{i,a}$ on its branch to distance $1+\theta$ from $x_i$.
Call the resulting tree the core, and use closed unit balls at
$h,w_{i,a},g_{i,a}$ in the tree constructed below.
On each trunk the hub reaches exactly depth $\theta/2$ from $o$.
Attach a unit segment at every trunk point of depth in
$(\theta/2,\theta)$ and at every label stem point at distance
in $(0,\theta)$ from $x_i$. The added segments are pairwise disjoint.
The closed unit ball centered at the tip of each
added segment is exactly that segment, since the path from its
tip to any point outside the segment passes through the attachment
point.

The moved $G_{i,a}$ covers the label stem at distances at least
$\theta$ from $x_i$ and both branches at its fork. In fact,
$d(g_{i,a},w_{i,a})=1-\theta$ and $d(g_{i,a},z_{i,a})=2\theta$.
Outside its own label branch, $W_{i,a}$ meets the core only at $x_i$.
Any original ball meeting an added segment contains its attachment point.
At a trunk attachment no original ball contains that point.
At an attachment point on the stem labeled $a$ at distance $s$ from $x_i$,
the only original ball containing that point is $W_{i,a}$, which covers an
initial part of the added segment of length $s$. On the core, only the corresponding $W$-balls meet $x_i$.
Every other point belongs to at most two members, including the ball
of its added segment if it lies on one. Thus the cover has order at most $m$.

The root $o$ is private to $H$. Its distances to $w_{i,a}$ and
$g_{i,a}$ are $1+\theta$ and $1+2\theta$, respectively, and the
balls on the added segments miss $o$.
The point $z_{i,a}$ is private to $G_{i,a}$. Its distance from
$w_{i,a}$ is $1+\theta$, and the hub, the balls on the other label branches,
and the balls on the added segments all miss $z_{i,a}$.
The original balls miss all segments added along the trunks. Each
segment added at distance $s$ from $x_i$ on the stem with label $a$
meets only one original ball, $W_{i,a}$, which covers an initial part
of length $s<1$. Thus the tip of each added segment is private to the ball centered at that
tip. Together, $H$, all the $G_{i,a}$ and the balls centered at the tips of
the added segments cover every point except the $x_i$.
The $W$-balls of a block are
distinct since each contains its own center outside the others.
A minimal subcover therefore retains exactly one $W_{i,a}$ per
block, giving a choice function.

Each component of the core minus $o$, with $o$ adjoined, is a finite
union of compact segments, so every Cauchy filter on the core converges
by the argument in Proposition~\ref{prop:near-two}. Collapse each added segment to its
attachment point to obtain the retraction $\pi$ onto the core.
If two points have distinct images under $\pi$, the path between them
contains both images. Thus $\pi$ is $1$-Lipschitz. Also,
$d(x,\pi(x))$ is the distance from $x$ to the core, since every path
from $x$ outside the core to the core passes through $\pi(x)$.
For a Cauchy filter $\mathcal F$ on the tree, the image filter under $\pi$
is Cauchy and hence converges to a point $c$ of the core. The distance to
the core is $1$-Lipschitz, so the image filter under this distance function
is Cauchy and converges to a number $\delta\geq0$ by Dedekind completeness
of $\mathbb R$.
If $\delta=0$, both $d(x,\pi(x))$ and $d(\pi(x),c)$ tend to zero
along $\mathcal F$, so $\mathcal F$ converges to $c$.
If $\delta>0$, intersect a filter member on which
the distance to the core is greater than $\delta/2$ with a member of
diameter less than $\delta$. The intersection lies in a single
attached segment $K$, since paths between distinct attached segments
pass through the core. By upward closure, $K\in\mathcal F$.
The family $\{\overline{F\cap K}^{\,K}:F\in\mathcal F\}$ has the
finite-intersection property. Compactness of $K$ gives a cluster
point of $\mathcal F$, to which the filter converges.
Every point has depth at most $1+4\theta$, so the diameter is at most
$2+8\theta<L$. Scaling back gives the lower bound for closed balls
and for the class allowing both types. The attachment points on each
trunk approach $x_i$, so every neighborhood of $x_i$ meets infinitely
many of the balls centered at the tips of unit segments attached to
that trunk.

Point-finiteness in assertion~\ref{itm:diam2-pointfinite} of
Theorem~\ref{thm:diam2-exact-cacfin} cannot be omitted, even for a
cover of an entire complete tree of diameter strictly less than $2r$.
For $r=1$, take a metric star with one branch of length $3/4$ and
branches of lengths $1/2-1/(4n)$ for $n\geq1$. Let $c_n$ be the point
of depth $1/2+1/(8n)$ on the fixed branch. The unit balls $B(c_n,1)$
contain that whole branch, and on every other branch they contain
precisely the points of depth less than $1/2-1/(8n)$. The corresponding
closed balls include the cutoff points. The tip of branch $2n+1$
lies strictly between the cutoffs for $n$ and $n+1$. Thus, with either
type chosen for each center, the balls form a strictly increasing
sequence with union the whole tree. Any subcover
has unbounded indices, so deleting any one member leaves a subcover.
The tree is complete by the same argument for a rooted union of compact
segments as in Proposition~\ref{prop:near-two}, and its diameter is
$5/4$. Rescaling gives the example for general $r$.

\section{Ball realizations of hypergraph vertex-cover relations}

The preceding sections concern real trees.
We next examine which vertex-cover relations of hypergraphs can be
realized by metric-ball covers of contractible complete geodesic
spaces, with an additional ball required in every subcover. This gives
a comparison with the choice bounds for locally finite open-ball
covers of real trees. Every ball in the construction is contractible.

The edge family may be empty, and a vertex cover may contain isolated vertices.
The faces of the nerve of a family are the empty simplex and the
nonempty finite subfamilies with nonempty intersection.
For hypergraphs with a uniform finite bound on edge size, we realize the
full vertex-cover relation as well as the prescribed nerve.

\begin{theorem}\label{thm:graph-ball-realization}
Fix a positive integer $q$.
Let $V$ be a set and let
$\mathcal E\subseteq\bigcup_{j=1}^{q}[V]^j$.
There are a contractible complete geodesic
metric space $Z$ and a locally finite open cover
\[
  \mathcal B=\{H\}\cup\{W_v:v\in V\}
\]
by pairwise distinct contractible open metric balls. The ball $H$
belongs to every subcover, and for each $D\subseteq V$,
\[
  \{H\}\cup\{W_v:v\in D\}\text{ covers }Z
  \quad\Longleftrightarrow\quad
  D\cap e\ne\varnothing\quad(e\in\mathcal E).
\]
Consequently, the inclusion-minimal vertex covers of
$(V,\mathcal E)$ correspond exactly to the minimal
subcovers of $\mathcal B$. The cover has order at most $q+1$.
The nerve of $\mathcal B$ is isomorphic to the simplicial cone on the
complex whose faces are the empty simplex, all singleton subsets of $V$, and
all nonempty subsets of edges in $\mathcal E$, with $W_v$ corresponding to
$v$ and $H$ to the apex.
\end{theorem}

\begin{proof}
We encode the incidence relation in a metric graph and
then pass to a cone whose metric balls realize the required
subcover relation.

Let $Y$ be a metric graph with root $o$, a vertex for each
$v\in V$, and a vertex $p_e$ for each $e\in\mathcal E$.
Use disjoint tagged copies for these three types of vertices,
writing $v$ again for the vertex corresponding to $v\in V$.
Join $o$ to every $v$ by an edge of length three, and join
$v$ to $p_e$ by an edge of length one exactly when $v\in e$.
For the corresponding finite incidence construction in directed
neighborhood complexes, see
\cite[proof of Proposition~4.7, p.~16 of arXiv version~2]{DochtermannSingh2023}.
All edge interiors are disjoint, and the graph is connected.
Write $d_Y$ for its path metric. Positive integer edge lengths ensure
shortest paths between vertices.

A path between two points in edge interiors either stays
on a shared edge or passes through a pair of their edge
endpoints. Comparing the lengths of the shortest routes through the four endpoint pairs
and, when the points lie on the same edge, the length of the direct segment
gives a shortest path. If one point is a vertex
and the other lies in an edge interior, the same argument
uses just the two endpoints of that edge.

Let $P$ be the vertex set of $Y$.
Every Cauchy filter in the metric graph $Y$ converges in ZF\@.
Distinct vertices are at distance at least one. For points
in edge interiors, $\rho(x)=d_Y(x,P)$ is attained at an
endpoint of an edge containing $x$. At vertices it is zero.
Every Cauchy filter on the reals converges in ZF by Dedekind
completeness. In fact, fix a bounded filter member $F_0$ and take
$a$ to be the supremum of the infima of filter members contained in
$F_0$, and $b$ the infimum of their suprema. Their finite-intersection
property gives $a\leq b$, while the Cauchy property gives $a=b$ and
convergence to this common value. Thus for a Cauchy filter $\mathcal F$ on $Y$, the
$1$-Lipschitz function $\rho$ has a limit $t\geq0$ along
$\mathcal F$. If $t>0$, take $F_0\in\mathcal F$ on which
$\rho>t/2$ and $F_1\in\mathcal F$ of diameter less than $t$.
For $x,y\in F_0\cap F_1$ in different edge interiors, every path
between them passes through vertices. Hence
$d_Y(x,y)\geq\rho(x)+\rho(y)>t$, which contradicts the choice of $F_1$.
Thus $F_0\cap F_1$ lies in a single closed edge.
This edge is compact and belongs to $\mathcal F$ by upward closure.
Compactness gives a cluster point of $\mathcal F$ in the edge,
and the Cauchy property ensures convergence to that point.
If $t=0$, take $F_0\in\mathcal F$ on which $\rho<1/8$
and $F_1\in\mathcal F$ of diameter less than $1/4$.
Each point of $F_0\cap F_1$ has a unique nearest vertex.
Those vertices must coincide, since distinct vertices
are at distance at least one. Denote the common nearest vertex by $p$.
For $x\in F_0\cap F_1$, we have $d_Y(x,p)=\rho(x)$.
Since $F_0\cap F_1\in\mathcal F$ and $\rho$ tends to zero along the
filter, the filter converges to $p$.

Every point is at distance at most four from $o$, with equality
exactly at the vertices $p_e$. On a root edge the distance
from $o$ ranges from zero to three, while on an edge from
$v$ to $p_e$ it is $3+t$, where $0\leq t\leq1$ measures
distance from $v$. Divide the graph metric by six to obtain
$(M,d)$. Then $\operatorname{diam}(M)\leq4/3$ and
\[
 d(o,x)\leq2/3,\qquad
 d(o,x)=2/3\ \Longleftrightarrow\
 x=p_e\text{ for some }e\in\mathcal E.
\]
For the cone distance formula, see
\cite[Appendix~B, pp.~520--521]{SiebenmannSullivan1979} and
\cite[Definition~1.3, p.~3 of arXiv version~2]{Sawicki2018Cone},
where the latter assumes a compact base.
We use the radius-one cone over $M$.
Define
\[
 Z=C(M)=\{*\}\cup(M\times(0,1]),
\]
where the apex $*$ is distinct from all pairs in $M\times(0,1]$.
Equip $Z$ with the distance
\[
 \begin{split}
 \delta(*,*)&=0,\qquad \delta(*,(x,r))=\delta((x,r),*)=r,\\
 \delta((x,r),(y,s))&=|r-s|+\min\{r,s\}d(x,y).
 \end{split}
\]
These formulas give a metric when the base has diameter
at most two. The bounds
$|r-s|\leq\delta((x,r),(y,s))\leq r+s$ give the triangle
inequality involving the apex. For three points of positive height,
the triangle inequality follows from that for $d$ except
when the intermediate point has smaller height than both endpoints.
Since $\operatorname{diam}(M)\leq2$, for $s\leq\min\{r,t\}$ we have
\[
 \min\{r,t\}d(x,z)\leq
 s\bigl(d(x,y)+d(y,z)\bigr)
 +2\bigl(\min\{r,t\}-s\bigr).
\]
For points $(x,r)$ and $(y,s)$ with $r\geq s>0$, descend
radially to height $s$ and follow a base geodesic at that height.
This path has length $r-s+s d(x,y)$, equal to the distance
between its endpoints, so it is a geodesic after parametrization
by arc length. To join a point to the apex, take its radial segment.
To prove completeness, consider the $1$-Lipschitz height projection, with
height zero at the apex. For any Cauchy filter on $C(M)$, the image filter
under this projection is Cauchy and hence converges to some $t\in[0,1]$.
If $t=0$, the filter converges to $*$.
If $t>0$, the set of points of height at least $t/2$ belongs to the filter.
On this set the projection to $M$ is $(2/t)$-Lipschitz, so the image
of the trace filter under this projection is Cauchy.
The convergence of Cauchy filters proved above for $Y$
is preserved by rescaling, so this image filter converges in $M$.
Together with convergence of the heights, this gives
a limit at height $t$ in $C(M)$.
Thus the cone is complete and geodesic. For $0\leq t\leq1$, let
$S_t$ multiply heights by $t$, fixing the apex and sending every
point to the apex when $t=0$. Since
$\delta(S_t p,S_t p')=t\delta(p,p')$ and
$\delta(S_t p,S_s p)\leq |t-s|$ for $p,p'\in Z$ and $s,t\in[0,1]$,
the radial contraction is jointly continuous.
We choose the ball about the interior point of the cone to miss exactly
the hyperedge markers. Put
\[
 H=B_\delta((o,3/5),4/5),\qquad
 W_v=B_\delta((v,1),1/4)\quad(v\in V).
\]
The apex is in $H$, since its distance from $(o,3/5)$ is $3/5$.
For $0<r\leq3/5$, the distance from $(o,3/5)$ to $(x,r)$
is at most $3/5$. For $r\geq3/5$, it equals
\[
 r-3/5+(3/5)d(o,x)\leq r-1/5\leq4/5.
\]
The distance from $(o,3/5)$ equals $4/5$ exactly at the points
$(p_e,1)$ with $e\in\mathcal E$.
Consequently,
\[
 C(M)\setminus H=\{(p_e,1):e\in\mathcal E\}.
\]
For $t<1$, every point of $S_t(H)$ has height less than one,
so $S_t(H)\subseteq H$ by the displayed description of the complement.
The same inclusion holds at $t=1$, and restricting the radial
contraction to $H$ proves its contractibility.
The marked point $(p_e,1)$ lies in $W_v$ exactly when
$v\in e$, since $d_Y(v,p_e)=1$ for
incident vertices and at least three for nonincident ones,
where $d_Y=6d$. A vertex path from $v$ to $p_e$ of length less
than three uses only incidence edges, and their number is odd,
so the path must be the single incidence edge. Only $H$ contains
the apex. Hence every subcover
contains $H$, and the claimed correspondence follows. The balls $W_v$ are distinct because their centers
are pairwise at distance at least $1/3>1/4$.

Each $W_v$ admits a radial deformation retraction onto
$B_d(v,1/4)\times\{1\}$. If $(x,s)\in W_v$,
then $s>3/4$ and $d(v,x)<1/4$. The distance
$\delta((v,1),(x,u))=1-u+u\,d(v,x)$ decreases
as $u$ increases from $s$ to $1$. The homotopy
$F_t(x,s)=(x,(1-t)s+t)$ therefore stays in $W_v$ and fixes
the height-one slice. For $p,p'\in W_v$ and $t,u\in[0,1]$,
$\delta(F_t p,F_u p')\leq (4/3)\delta(p,p')+|t-u|/4$,
by the cone metric formula and the lower height bound.
Hence the homotopy is jointly continuous.
Measured in the original graph metric $d_Y$, the base ball
consists of a root-edge segment at $v$, the full incidence
edges from $v$ to $p_e$ for $v\in e$, and, on every other
edge incident with such a $p_e$, the points at distance
less than $1/2$ from $p_e$. With its intrinsic path metric,
this union is a real tree. If $x$ is in the ball and
$d_Y(x,y)<3/2-d_Y(v,x)$, a shortest path from $x$ to $y$
stays in the ball. The intrinsic and ambient metrics thus
induce the same topology on the ball. The metric on the height-one slice is the restriction of $d=d_Y/6$.
Contraction along tree paths to $v$ is jointly continuous for the
intrinsic tree metric and hence for the topology of that slice.
Thus $W_v$ is contractible.

For $x\in M$, let $F_x=\{v\in V:d(v,x)<1/3\}$. We have
$|F_x|\leq q$. At $o$ this set is empty. On a root edge $ou$ we have
$F_x\subseteq\{u\}$, and on an incidence edge $up_e$ we have $F_x\subseteq e$.
In $d_Y$, both endpoints of either edge are at distance at least two
from every label outside $\{u\}$ for a root edge and outside $e$ for an
incidence edge. The bound then holds
throughout the edge by the endpoint formula for distances.
For $v\notin F_x$ and $0<r\leq1$,
\[
 \delta((v,1),(x,r))\geq1-r+r/3\geq1/3.
\]
A ball of radius $1/12$ about $(x,r)$ therefore meets no $W_v$ with $v\notin
F_x$.
At the apex, a radius-$1/2$ ball misses every $W_v$,
whose centers have height one and radii $1/4$.
Hence $B_\delta(z,1/12)$ meets at most $q+1$ members for every $z\in Z$.
In particular, $\mathcal B$ is locally finite and has
cover order at most $q+1$. When $V=\varnothing$,
$M=\{o\}$, the cone is isometric to $[0,1]$, and $H=Z$,
so the cover has order one.
If $V\ne\varnothing$ and $\mathcal E=\varnothing$, then $H=Z$.
The centers of distinct $W_v$ are at distance one, so these
balls are pairwise disjoint and the cover has order two.

A nonempty finite subfamily of the $W_v$
has nonempty intersection if and only if its indexing set
is a singleton or is contained in an edge $e$.
If $(x,r)\in W_v$, then $d(v,x)<1/4$, so $v\in F_x$.
The description of $F_x$ above proves the forward implication.
Conversely, all $W_v$ with $v\in e$ contain
$(p_e,1)$, and together with $H$ they contain $(p_e,19/20)$,
whose distances to the centers of $H$ and $W_v$ are $3/4$ and $5/24$,
respectively. For every $v\in V$, including each isolated
hypergraph vertex, $W_v$ meets $H$ at $(v,1)$. Thus
the nerve is the stated simplicial cone. If $V=\varnothing$,
the base complex has only the empty simplex and the nerve has
just the vertex $H$.
\end{proof}

In a finite hypergraph, consider the family of inclusion-minimal vertex
covers. The minimal sets meeting every member of this family are
precisely the inclusion-minimal edges
\cite[Corollary, p.~301]{EdmondsFulkerson1970}.
Suppose a space $Z$ has a cover
$\{H\}\cup\{W_v:v\in V\}$ by distinct nonempty members satisfying the
displayed equivalence of Theorem~\ref{thm:graph-ball-realization}.
For a finite inclusion-minimal edge $e$, put
$B=H\cup\bigcup_{v\in V\setminus e}W_v$.
Then $B\ne Z$, but $B\cup W_v=Z$ for every $v\in e$, since
$(V\setminus e)\cup\{v\}$ meets every edge. It follows that
$Z=B\cup\bigcap_{v\in e}W_v$. Both sets are nonempty, since $H\subseteq B$
and $Z\setminus B\subseteq\bigcap_{v\in e}W_v$. If the cover members are
open, then $B$ is open, and so is $\bigcap_{v\in e}W_v$ because $e$ is
finite. If $Z$ is also connected, the two sets must intersect. A point of their intersection belongs to all $|e|$ members
indexed by $e$ and to at least one further member from the union $B$.
Thus it belongs to at least $|e|+1$ cover members.

The following theorem allows infinite hyperedges and characterizes when
the subcover relation can be realized by a locally finite open ball cover
of bounded order, without prescribing the nerve.

\begin{theorem}\label{thm:threefold-representation-criterion}
Fix a positive integer $q$.
Let $V$ be a set and let $\mathcal E$ be a family of nonempty
subsets of $V$. The following statements are equivalent in ZF\@.
\begin{enumerate}
\item Every $e\in\mathcal E$ contains a member
$f\in\mathcal E$ with $1\leq|f|\leq q$.
\item There are a contractible complete geodesic metric space
$Z$ and a locally finite open cover
$\{H\}\cup\{W_v:v\in V\}$ of order at most $q+1$ by
pairwise distinct contractible open metric balls. The ball $H$
belongs to every subcover, and for each $D\subseteq V$,
\[
 \{H\}\cup\{W_v:v\in D\}\text{ covers }Z
 \quad\Longleftrightarrow\quad
 D\cap e\ne\varnothing\quad(e\in\mathcal E).
\]
\end{enumerate}
\end{theorem}

\begin{proof}
Assume the first statement and let $\mathcal E_{\min}$ consist of
the inclusion-minimal members of $\mathcal E$. Every edge contains a finite edge of size at most $q$, which in turn
contains an inclusion-minimal edge by finite descent. In particular, every
inclusion-minimal edge has size at most $q$. A set $D\subseteq V$
meets every member of $\mathcal E$ if and only if it meets every member
of $\mathcal E_{\min}$. Apply Theorem~\ref{thm:graph-ball-realization}
to $(V,\mathcal E_{\min})$ to obtain the second statement.

For the converse, it suffices that $Z$ be connected and that the
displayed equivalence hold for an open cover $\{H\}\cup\{W_v:v\in V\}$
of order at most $q+1$ by distinct nonempty members. Fix an edge
$e\in\mathcal E$. The set $V\setminus e$ does not meet $e$, so there is
a point $x\in Z$ outside $H$ and every $W_v$ with $v\in V\setminus e$. Put
\[
 F=\{v\in V:x\in W_v\}.
\]
Since the family covers $Z$ and $x\notin H$, we have
$\varnothing\ne F\subseteq e$. The order bound gives $|F|\leq q+1$.
The subfamily indexed by $V\setminus F$, together
with $H$, also misses $x$. Hence some
$f\in\mathcal E$ is contained in $F$. Since $F$ is finite, it contains
an inclusion-minimal edge $f_0\in\mathcal E$, obtained by finite descent
from $f$. The lower-bound observation preceding this theorem gives
cover order at least $|f_0|+1$, so $|f_0|\leq q$. As $f_0\subseteq e$,
this proves the first statement.
\end{proof}

At $q=1$, one can use a complete real tree in the second statement
of Theorem~\ref{thm:threefold-representation-criterion}. Put
$S=\{v\in V:\{v\}\in\mathcal E\}$ and assume that every edge meets $S$.
A subset of $V$ meets every edge precisely when it contains $S$.
Attach a segment of length one for each $v\in S$ and a segment of length
$1/2$ for each $v\in V\setminus S$ to a single root $o$. Let $H=B(o,1)$
and let $W_v$ be the open ball of radius $1/4$ centered at the tip of
the corresponding segment. The root is private to $H$. The tips indexed by $S$ are precisely the points
outside $H$, and each is private to its corresponding $W_v$. The $W_v$ are disjoint and meet $H$, and the
ball $B(o,1/4)$ meets none of the $W_v$.
Away from $o$, a sufficiently small neighborhood lies on a single
segment and meets at most two cover members. Thus the cover is locally
finite.
The compact-segment argument from Proposition~\ref{prop:near-two}
shows that the tree is complete in ZF.

For $q\geq2$, the ambient space in
Theorem~\ref{thm:threefold-representation-criterion} cannot always
be taken to be a real tree. Let $V=\{a,b,c\}$ and
$\mathcal E=[V]^2$. Each pair $e\in\mathcal E$ is an inclusion-minimal
edge. By the observation preceding the theorem, there must be a
point outside $H\cup\bigcup_{v\in V\setminus e}W_v$ that lies in
both balls indexed by $e$. These three points give the forbidden
incidences described after Proposition~\ref{prop:convex-triples}.
The argument uses only the subcover equivalence and rules out such a
realization even if both ball types and different radii are allowed.

Consider the realizations in the second statement of
Theorem~\ref{thm:threefold-representation-criterion} with point-finiteness
in place of local finiteness and no prescribed order bound. Such a
realization exists exactly when every edge contains a finite member
of $\mathcal E$.
Whenever such a realization exists, it can be chosen locally finite.
For necessity, fix $e\in\mathcal E$ in a point-finite realization.
As in the converse proof, choose a point $x$ missed by $H$ and all
$W_v$ with $v\in V\setminus e$. Then $F=\{v\in V:x\in W_v\}\subseteq e$
is finite.
The family indexed by $V\setminus F$, together with $H$, also misses $x$,
so some edge is contained in $F$ by the subcover equivalence.
For sufficiency, pass to the inclusion-minimal edges, which are all finite,
and use the construction from the proof of
Theorem~\ref{thm:graph-ball-realization} for this family. The sets $F_x$ in
that proof are still finite, since each is empty, contained in a singleton,
or contained in an individual finite edge. For $(x,r)\in M\times(0,1]$, the
ball of radius $1/12$ about $(x,r)$ meets at most $|F_x|+1$ cover members.
The ball of radius $1/2$ about the apex still meets none of the $W_v$.
For example, take pairwise disjoint edges of all positive finite sizes.
The resulting cover is locally finite, and the lower bound for
inclusion-minimal edges rules out any finite order bound in every
connected open realization of the same subcover relation.

It is not enough to require that every inclusion-minimal edge be
finite. Take $V=\omega\cup\{v_*\}$ with $v_*\notin\omega$ and let
\[
 \mathcal E=\{\{v_*\}\}\cup\{\{n,n+1,\ldots\}:n\in\omega\}.
\]
The only inclusion-minimal edge is $\{v_*\}$, but no tail of $\omega$
contains a finite edge. Hence there is no point-finite realization
of this subcover relation. Every vertex cover contains $v_*$ and
has unbounded intersection with $\omega$. Deleting any one natural
number from such a cover leaves a vertex cover, so none is
inclusion-minimal.

For an open cover of order at most $q+1$ satisfying the subcover
equivalence, the deduction that each edge contains an edge of size
at most $q$ uses connectedness of $Z$.
To see this,
take $V$ of size $q+1$ and let $\mathcal E=\{V\}$.
On the discrete space
$X=\{h,x\}\cup\{t_v:v\in V\}$ with all these points distinct, put
\[
H=\{h\}\cup\{t_v:v\in V\},\qquad W_v=\{x,t_v\}
 \quad(v\in V).
\]
These $q+2$ distinct open sets form a locally finite cover
of order $q+1$. Every subcover contains $H$, since no $W_v$ contains $h$.
$\{H\}\cup\{W_v:v\in D\}$ covers $X$ precisely when
$D\cap V\ne\varnothing$, even though $\mathcal E$
has no edge of size at most $q$.

\begin{corollary}\label{cor:threefold-order-sharp}
Suppose a hypergraph $(V,\mathcal E)$ has an inclusion-minimal
edge of size two. An open cover $\{H\}\cup\{W_v:v\in V\}$ of a
connected space $Z$ by distinct nonempty members has order at least
three if it satisfies the displayed equivalence in
Theorem~\ref{thm:graph-ball-realization} for every $D\subseteq V$.
This bound is attained whenever every edge of $\mathcal E$
contains an edge of size at most two.
\end{corollary}

\begin{proof}
The lower-bound observation preceding
Theorem~\ref{thm:threefold-representation-criterion} gives order at
least three.
Under the stated finite-edge condition,
Theorem~\ref{thm:threefold-representation-criterion} with $q=2$
gives a cover of order at most three.
\end{proof}

\begin{corollary}\label{cor:fourfold-order-sharp}
Suppose a hypergraph $(V,\mathcal E)$ has an inclusion-minimal
edge of size three. An open cover $\{H\}\cup\{W_v:v\in V\}$ of a
connected space $Z$ by distinct nonempty members has order at least
four if it satisfies the displayed equivalence in
Theorem~\ref{thm:graph-ball-realization} for every $D\subseteq V$.
This bound is attained whenever every edge of $\mathcal E$
contains an edge of size at most three.
\end{corollary}

\begin{proof}
The same lower-bound observation gives order at least four. Under the stated finite-edge condition,
Theorem~\ref{thm:threefold-representation-criterion} with $q=3$
gives a cover of order at most four.
\end{proof}

For any family of sets, its point-incidence hypergraph has the
members of the family as vertices. Each point in the union
determines an edge consisting of all members that contain it.
Subfamilies with the same union correspond to vertex covers.
For finite families the same criterion is expressed in terms of the
code of point-incidence patterns
\cite[Definition~2.7 and the following equivalence, p.~5 of
arXiv v3]{CruzGiustiItskovKronholm2019}. When each
point of the union lies in exactly two members, this hypergraph is a graph.
Complements of its inclusion-minimal vertex covers are maximal
independent sets \cite[Section~1, p.~1]{CsernakSoukup2023}.

\begin{corollary}\label{cor:connected-sets-ac}
Over ZF, the axiom of choice is equivalent to the assertion that
every locally finite open cover of a contractible complete geodesic
metric space has a minimal subcover whenever its order is at most
three. This equivalence also holds when every cover member is
required to be a contractible open metric ball.
\end{corollary}

\begin{proof}
The forward implication follows from
Proposition~\ref{prop:pointfinite-ac}. Conversely, assume the assertion
for covers by contractible open metric balls. Let $\mathcal U$ be an
exactly twofold open cover of a discrete metrizable space. Apply
Theorem~\ref{thm:graph-ball-realization} with $q=2$ to its point-incidence
graph. A minimal subcover of the resulting ball cover gives a minimal
vertex cover of this graph, hence a minimal subcover of $\mathcal U$.
Proposition~\ref{prop:pointfinite-ac} now gives the axiom of choice.
\end{proof}

The nerve of a finite family need not determine its code of point-incidence
patterns \cite[Section~2.1, p.~4 of arXiv v3]{CruzGiustiItskovKronholm2019}.
Nor does it always determine the subcover relation.
A simplicial complex on an arbitrary vertex set
is the nerve of the locally finite cover by truncated open stars in
its metric realization
\cite[proof of Proposition~3.3.7, p.~116]{FritschPiccinini1990}.
In comparisons of realizations, view each nerve as a complex on
$\{h\}\cup V$, where a fixed label $h\notin V$ represents $H$ and
$v$ represents $W_v$.
For example, on $V=\{a,b,c\}$, the edge families
$\{\{a,b\}\}$ and $\{\{a,b\},\{c\}\}$ give the same nerve in
Theorem~\ref{thm:graph-ball-realization}, but the latter requires $W_c$
in every subcover whereas the former does not.

Even the distances between the ball centers can be held fixed while
changing the subcover relation. In the construction for
Theorem~\ref{thm:diam2-exact-cacfin} at $r=1$, remove all the witness
segments $(B_n,p_n]$ from $T$. The remaining tree $T'$ is a closed
convex subspace of $T$ containing every ball center. Restricting the
balls to $T'$ therefore leaves their radii and center distances
unchanged. The points $o$, $z_{n,a}$ and $w_{n,a}$ used to distinguish
the balls are all retained. Every finite subfamily still meets the
backbone arbitrarily close to $q$, so the nerves agree under the
common ball labels.
Local finiteness, local compactness and $\sigma$-compactness pass to
$T'$. The distances between the tips $z_{n,a}$ still give diameter
two, and the Cauchy sequence $(x_n)$ still has no limit in $T'$.
On $T'$, the restricted balls $H$ and all $G_{n,a}$ form a minimal
subcover, with private points $o$ and $z_{n,a}$. On $T$, those balls
miss the points $p_n$. In particular, if the sequence $(A_n)$ has no
choice function, the cover of $T'$ has a minimal subcover while the
cover of $T$ does not.

Jeffs and Novik give convex union
representations of finite simplicial cones by taking the set
corresponding to the cone vertex to be the entire Euclidean
space \cite[Proposition~8.2]{JeffsNovik2021}. Their construction
thus has a one-member subcover.
For finite $V$, the same nerve and subcover relation as in
Theorem~\ref{thm:graph-ball-realization} can be realized by Euclidean open convex
sets covering their own union, using a theorem of Cruz, Giusti, Itskov and Kronholm
\cite[Theorem~1.2, pp.~2 and~12 of arXiv version~3]{CruzGiustiItskovKronholm2019}.
Let $\Delta$ be the complex whose faces are the empty simplex, all singleton
subsets of $V$, and all nonempty subsets of the edges.
Prescribe the exact sets of indices of
members containing points of the ambient Euclidean space to be
$\varnothing$, $\{h\}\cup\sigma$ for $\sigma\in\Delta$,
and $e$ for $e\in\mathcal E$. Every inclusion-maximal pattern contains
$h$, and all
intersections of nonempty subfamilies of maximal patterns occur on the list.
Their theorem therefore gives an open convex realization. The patterns $\{h\}$
and $\{h,v\}$ for $v\in V$ make the members nonempty and pairwise distinct.
The nerve consists of all subsets of the prescribed patterns, so it is the
cone on $\Delta$.
On the union, the pattern $\{h\}$ forces the distinguished member into every
subcover, and the patterns $e\in\mathcal E$ require the remaining indices to
meet every edge. If $\mathcal E\ne\varnothing$, this requires at least two
members in each subcover.
For arbitrary $V$ with a uniform finite bound on the sizes of the edges,
Theorem~\ref{thm:graph-ball-realization} realizes this nerve and subcover
relation by metric balls in a contractible complete geodesic space.

Suppose every edge contains a finite member of $\mathcal E$.
The inclusion-minimal edges are then finite and have the same vertex
covers as $\mathcal E$. In any realization and for any such edge $e$,
take $x$ outside
$H\cup\bigcup_{v\in V\setminus e}W_v$.
By the union identity in the observation preceding
Theorem~\ref{thm:threefold-representation-criterion},
$x\in\bigcap_{v\in e}W_v$, so its set of labels is exactly $e$.
Consequently the nerve induced by the vertices $W_v$
must contain the empty simplex, all singletons, and all
nonempty subsets of the inclusion-minimal edges.
The locally finite construction above, applied to the inclusion-minimal
edges, has this induced nerve by the intersection calculation in the
proof of Theorem~\ref{thm:graph-ball-realization}. It therefore attains
the smallest such induced nerve.

If a connected open realization has this smallest induced nerve,
its full nerve must be the cone on it. For each inclusion-minimal edge
$e$, the connectedness argument gives a point of $\bigcap_{v\in e}W_v$
in $H\cup\bigcup_{v\in V\setminus e}W_v$. The point cannot lie in $W_w$ for
$w\in V\setminus e$. Otherwise $e\cup\{w\}$ would be a face of the induced
nerve, so a minimal edge would properly contain $e$. Hence $H$ meets
$\bigcap_{v\in e}W_v$. If a vertex $v$ belongs to no inclusion-minimal edge, then $W_v$ is disjoint
from every other $W_w$ and must meet $H$ by connectedness.
Among connected open realizations of the same subcover relation, any
full nerve contained in the constructed one has the same induced nerve
and is therefore the same cone. Thus the constructed nerve is inclusion-minimal.

A least full nerve in this class need not exist. Fix a positive integer $q$ and let
$V=\{v_1,\ldots,v_q,w\}$ consist of $q+1$ vertices. Set $e=V\setminus\{w\}$
and $\mathcal E=\{e,\{w\}\}$. In $[0,3]$, put $W_{v_i}=(t_i,3]$ for distinct
$t_i\in(3/2,7/4)$. Take $H=(1/2,2)$ and $W_w=[0,3/4)$.
Interchanging the roles of $H$ and $W_w$ gives a second realization
of the same subcover relation. Both have order $q+1$.
All members are open balls of radius $3/4$ in $[0,3]$. The points $0$ and $1$
force both distinguished intervals into each subcover, and $3$ forces
at least one $W_{v_i}$. One such ball suffices with the two intervals.
With the common labels fixed above, the only edges between $e$ and $\{h,w\}$
are the pairs $\{v_i,h\}$ in the first intersection graph and
the pairs $\{v_i,w\}$ in the second. A nerve contained in both would
have disconnected intersection graph, which is impossible for
an open cover of a connected space.

\section{Well-orderable networks and separability}

We use a well-orderable network to well-order a point-finite family of
nonempty open or regular closed sets in ZF.
A set is regular closed if it equals the closure of its interior.
A network is a family $\mathcal N$ of subsets such
that each point of each open set $U$ lies in a member of $\mathcal N$
contained in $U$. In the presence of choice, the countability of
point-finite open families in separable spaces is classical
\cite[p.~673]{Junnila1979}.

\begin{theorem}\label{thm:wellordered-base}
In ZF, let $X$ have a network indexed by an ordinal $\kappa$.
Every point-finite family of distinct nonempty subsets of $X$, each
open or regular closed, admits an injection into $\kappa\times\omega$
and has an inclusion-minimal subfamily with the same union.
This applies to every second-countable space and every separable
metrizable space.
\end{theorem}

\begin{proof}
Fix a network $\{N_\alpha:\alpha<\kappa\}$ for $X$ and let
$\mathcal U$ be a family as in the theorem. Each $U\in\mathcal U$ has
nonempty interior. Let $a(U)$ be the least $\alpha$ such that
$N_\alpha\ne\varnothing$ and $N_\alpha\subseteq\operatorname{int} U$.
Each set
\[
  \mathcal U_\alpha=\{U\in\mathcal U:a(U)=\alpha\}
\]
is finite. If $\mathcal U_\alpha$ is nonempty, then
$N_\alpha\ne\varnothing$, so fix a point in $N_\alpha$.
Every member of $\mathcal U_\alpha$
contains this point. No simultaneous choice of points from the different
$N_\alpha$ is involved.

Tachtsis uses the fact that the power set of a well-ordered set is
linearly orderable \cite[proof of Theorem~5.1, p.~10 of the First View version]{TachtsisUltrafilters2025},
referring there to Theorem~5.5, p.~76, of Rubin and Rubin
\cite{RubinRubin1985}.
For distinct open sets $U$ and $V$, a point in their symmetric
difference belongs to a network member contained in one set but
not the other. Thus some network member satisfies exactly one of
$N_\beta\subseteq U$ and $N_\beta\subseteq V$. At the least such $\beta$, put the set
containing that network member before the other.
This comparison is transitive. If $U$ precedes $V$ and $V$ precedes
$W$, the first distinguishing indices for the two comparisons are
necessarily distinct. At the smaller of them, $U$ contains the network
member and $W$ does not. At every earlier index, the containment
conditions for $U$ and $W$ agree.
This gives a linear order on the open subsets of $X$. Compare the
members of $\mathcal U$ by their interiors in this order, putting an
open member first when two distinct members have the same interior.
Among open members the interior determines the member, and among
regular closed members it determines the member by closure.
The order on each finite $\mathcal U_\alpha$ is a well-order, with a uniquely
determined finite rank for every member. Tachtsis also uses the fact that
the union of a well-ordered family of finite linearly ordered sets can be well-ordered
\cite[proof of Proposition~5.9, p.~15 of the First View version]{TachtsisUltrafilters2025}.
Ordering first by $a(U)$ and then by this rank gives a well-order of
$\mathcal U$. The map sending $U$ to the pair consisting of $a(U)$ and its
rank in $\mathcal U_{a(U)}$ is an injection into $\kappa\times\omega$.

Use the ordinal indices of $\mathcal U$ as distinct colors. Because the family is point-finite, each point of its union belongs to a
unique member of largest index. Lemma~\ref{lem:color-deletion} therefore gives a minimal subfamily
with the same union. Levshenko's transfinite deletion argument
\cite[strengthening of Lemma~1, p.~480]{Levshenko1957} also applies to this
family, since it uses point-finiteness and a well-order but not openness.
Tachtsis proves the corresponding point-finite open-cover theorem under
the Well-Ordering Theorem in ZFA by transfinite recursion
\cite[Theorem~4.1]{Tachtsis2025}.

Every second-countable space has a well-orderable network.
For a separable metric space, the balls with positive rational
radii centered at a fixed countable dense set give a well-orderable
base in ZF\@. Repeated balls can be removed by keeping the first index
of each distinct ball in a well-order of the indexing pairs.
\end{proof}

On a separable real tree, the minimal-subfamily conclusion also holds
for a point-finite family $\mathcal U$ of nonempty sets, each either open or both
closed and convex. Fix a countable dense set and let $Q$ consist of all rational
division points of segments between its members, including the
endpoints. The set $Q$ is countable, and its intersection with every nondegenerate
segment is dense in that segment. Given two distinct interior points of a segment, choose points of
the dense set sufficiently close to them that their projections onto the
segment are distinct. The segment between the chosen points contains the
segment between the projections and has rational division points
on that subsegment. This argument applies in every relatively open
subarc. See \cite[Remark~4, p.~9 of arXiv version~2]{ElekTardos2022}
for the arc-density property on separable complete real trees.

Every nonsingleton closed convex member is the closure of its trace on
$Q$, and every nonempty open member meets $Q$. Assign each nonsingleton
member $U$ to the first point of $Q\cap U$ in a fixed enumeration of $Q$.
Point-finiteness makes each fiber finite. Within each fiber, order
open members by the network comparison above. Among the other members,
compare two sets at the first point of $Q$ belonging to exactly one of
them and put the member containing that point first. Put the open
members before the others. This well-orders the nonsingleton members.
We leave the singleton members unordered. For example, the
singletons of $[0,1]$ already form a minimal cover, whereas a well-order
of this family would give a well-order of the interval.
Apply Lemma~\ref{lem:color-deletion} to the nonsingleton members, taking as
the target all points $x\in\bigcup\mathcal U$ such that $\{x\}\notin\mathcal
U$. Add the singleton $\{x\}$ for each point $x\in\bigcup\mathcal U$ not
covered by the selected nonsingleton members.
Each retained singleton has its own private point, and the private
points in the target remain private to the selected nonsingletons.
In particular, point-finite families of open and closed balls on a
separable real tree admit such subfamilies regardless of the diameter
or the radii.

For separable $T_1$ spaces, the universal assertion that every
point-finite open cover has a minimal subcover is equivalent over ZF
to $\mathrm{CAC}_{\mathrm{fin}}$. For sufficiency, fix an enumeration
of a countable dense set. Assign each member of the cover to the first
enumerated point that it contains. Point-finiteness gives finite fibers.
Countable choice for finite sets supplies a linear order on each nonempty fiber by choosing
from its finite set of linear orders. Order the cover by the enumeration
and then by the fiber orders, and apply Lemma~\ref{lem:color-deletion}.

Conversely, let $(A_n)_{n\geq1}$ be a sequence of nonempty finite sets
and put $B_n=A_n\times\{0,1,2\}$. Let $X_n$ be the $n$-tagged copy
of $\omega\sqcup[B_n]^2$ with the cofinite topology and give
$X=\bigsqcup_n X_n$ the disjoint union topology. The copies of $\omega$
together form a countable dense set. For each $b\in B_n$, take the
set in $X_n$ consisting of its copy of $\omega$ and all pairs
containing $b$. The complement in $X_n$ is finite. Since $|B_n|\geq3$,
any two labels in $B_n$ are distinguished by a pair containing just
one of them. These sets form a locally finite open cover of the
separable $T_1$ space $X$, since each $X_n$ is open and meets only its
finitely many labeled members. A subfamily covers $X_n$ exactly when
its labels in $B_n$ meet every pair. This requires at least one label,
so the copy of $\omega$ in $X_n$ is covered as well. By the pair-incidence
argument in Proposition~\ref{prop:pointfinite-ac}, a minimal subcover omits exactly one
label in each $B_n$. The first coordinates of the omitted labels give a
choice function. The equivalence therefore holds even when restricted
to locally finite open covers.

\begin{corollary}\label{cor:threshold}
For $m\in\{1,2,3,4\}$, let $P_m$ mean that, on every
topological space, every open cover of order at most $m$
has a minimal subcover. Let $Q_m$ mean the same for
connected spaces.
In ZF, $P_1$, $Q_1$, and $Q_2$ hold, while $P_2$, $P_3$, $P_4$,
$Q_3$, and $Q_4$ are each equivalent to the axiom of choice.
For both $Q_3$ and $Q_4$,
it suffices to consider locally finite covers of complete metric
$\mathbb R$-trees.
\end{corollary}

\begin{proof}
For $P_1$ and $Q_1$, every nonempty member is necessary.
Proposition~\ref{prop:order-two} gives $Q_2$.
Proposition~\ref{prop:pointfinite-ac} gives the necessity of
choice for $P_2$, and hence for $P_3$ and $P_4$.
Proposition~\ref{prop:open-three-ac} gives the necessity for
$Q_3$, and hence for $Q_4$. Under choice,
Proposition~\ref{prop:pointfinite-ac} gives minimal subcovers in
all these cases, since finite-order covers are point-finite.
\end{proof}

Proposition~\ref{prop:pointfinite-ac} also answers the question about the
Boolean Prime Ideal Theorem in
\cite[Section~4, Open question~1]{Tachtsis2025}.

\begin{corollary}\label{cor:bpi}
If ZF is consistent, the Boolean Prime Ideal Theorem does not imply
over ZF that every point-finite open cover of every topological space
has a minimal subcover.
\end{corollary}

\begin{proof}
By Proposition~\ref{prop:pointfinite-ac}, the latter assertion implies
the axiom of choice. The relative consistency of the Boolean Prime Ideal
Theorem with the failure of choice follows from the theorem of Halpern
and L\'evy \cite{HalpernLevy1971}. For the statement and a proof, see
\cite[Theorem~1, p.~543, and its proof, pp.~543--546]{Repicky2015}.
\end{proof}

The assertion that every convex family of order at most four in any real
tree has an inclusion-minimal subfamily with the same union is equivalent to
$\mathrm{AC}_2\wedge\mathrm{AC}_3$. For families of open or closed balls
of radii at least $r>0$ on trees of diameter at most $2r$, existence
follows in ZF under a finite order bound, and also for point-finite
families on complete trees. Over all real trees at this diameter bound,
the point-finite assertion is equivalent to $\mathrm{CAC}_{\mathrm{fin}}$.

For $D>2r$ and an integer $m\geq2$, Corollary~\ref{cor:diameter-order-phase}
gives the exact strength for locally finite covers of order at most $m$
of real trees of diameter at most $D$ by balls of radii at least $r$.
It is $\mathrm{AC}_{\leq m-1}$ for all-open or all-closed covers and
$\mathrm{AC}_{\leq m}$ when both ball types are allowed. The witnesses use
equal-radius balls on complete trees. If local finiteness is not assumed,
then for the same diameter and radius bounds and $m\in\{2,3,4\}$ the exact
principle is $\mathrm{AC}_{\leq m-1}$ for all-open covers.
It is $\mathrm{AC}_{\leq m}$ for all-closed covers and also for the
class allowing both ball types.

\end{document}